\documentclass[11pt,a4paper]{article}
\usepackage{amsmath,amssymb,amsthm}
\usepackage[T1]{fontenc}
\usepackage{lmodern}
\usepackage{geometry,graphicx}
\ifdefined\stockheight\stockheight=\paperheight\fi
\ifdefined\stockwidth\stockwidth=\paperwidth\fi
\usepackage{hyperref}
\hypersetup{hidelinks,pdftitle={Hausdorff and box dimensions of fractal interpolation surfaces},pdfauthor={Robert Małysz},pdflang={en}}
\allowdisplaybreaks[2]

\newtheorem{maintheorem}{Theorem}

\newtheorem{lemma}{Lemma}[section]
\newtheorem{prop}[lemma]{Proposition}
\newtheorem{theorem}[lemma]{Theorem}
\newtheorem{corollary}[lemma]{Corollary}

\newtheorem{randomgraph}{Theorem}

\theoremstyle{definition}
\newtheorem{definition}[lemma]{Definition}
\newtheorem{example}[lemma]{Example}
\newtheorem{remark}[lemma]{Remark}

\numberwithin{equation}{section}
\newcommand{\Gr}{\operatorname{Gr}}
\newcommand{\HH}{\dim_{\mathrm H}}
\newcommand{\BB}{\dim_{\mathrm B}}
\newcommand{\loB}{\underline{\dim}_{\mathrm B}}
\newcommand{\upB}{\overline{\dim}_{\mathrm B}}
\newcommand{\osc}{\operatorname{osc}}
\newcommand{\Lip}{\operatorname{Lip}}
\newcommand{\PP}{\mathbb P}

\newcommand{\R}{\mathbb R}
\newcommand{\Z}{\mathbb Z}
\newcommand{\one}{\mathbf 1}
\newcommand{\cN}{\mathcal N}

\newcommand{\cT}{\mathcal T}
\newcommand{\cL}{\mathcal L}
\newcommand{\cB}{\mathcal B}
\newcommand{\cR}{\mathcal R}
\newcommand{\cC}{\mathcal C}
\newcommand{\smin}{r_{\min}}
\newcommand{\smax}{r_{\max}}
\newcommand{\Cd}{C_{\mathrm d}}
\newcommand{\fw}[1]{\mathsf{#1}}
\newcommand{\TD}{T_{\Delta}}
\newcommand{\cX}{\mathcal X}
\newcommand{\cY}{\mathcal Y}
\newcommand{\prj}{\operatorname{pr}}
\newcommand{\asec}{\alpha_{\mathrm{sec}}}
\newcommand{\alev}{\alpha_{\mathrm{lev}}}

\usepackage{microtype}
\usepackage{bookmark}
\hypersetup{bookmarksopen=false,bookmarksnumbered=true}
\title{Hausdorff and box dimensions of\\fractal interpolation surfaces}
\author{Robert Ma{\l}ysz\\[0.35em]
{\small Faculty of Mathematics and Information Science, Warsaw University of Technology}\\
{\small Koszykowa 75, 00-662 Warsaw, Poland}\\
{\small\href{mailto:robert.malysz@pw.edu.pl}{\texttt{robert.malysz@pw.edu.pl}}\qquad
\href{https://orcid.org/0009-0008-2687-7632}{ORCID 0009-0008-2687-7632}}}
\date{}
\begin{document}
\maketitle
\begin{abstract}
We determine the Hausdorff and box dimensions of bilinear fractal interpolation surfaces on square grids, Massopust surfaces on triangles and the four-map surfaces of Geronimo and Hardin. For nondegenerate data and every common vertical factor $0<|s|<1$, both dimensions equal $\max\{2,3+\log_N|s|\}$, where $N$ is the grid order. This removes the exceptional parameters in earlier results for the two triangular models with a common factor.

The triangular systems preserve the vertical direction, while the square maps need not be affine. We study horizontal sections through affine recursions in random environments. On the square and the Massopust triangle we allow a Lipschitz factor $s(t)$ depending on the image level, with $0<|s(t)|<1$. Under explicit conditions on the data, both dimensions equal $\max\{2,1+\log_N\Lambda\}$, where $\Lambda$ is the spectral radius of a transfer operator. On the square we also prove a box dimension dichotomy for arbitrary data.

We construct surfaces of Hausdorff dimension arbitrarily close to three with Lipschitz horizontal sections at Lebesgue-almost every level. The graph over the exceptional levels retains the full Hausdorff dimension of the surface.

\insert\footins{\small\hsize=\textwidth\noindent \textit{2020 Mathematics Subject Classification.} Primary 28A80, Secondary 37C45.\newline\textit{Key words and phrases.} Fractal interpolation surfaces, Hausdorff dimension, box dimension, transfer operators, horizontal sections.\par}
\end{abstract}

\section{Introduction}\label{sec:intro}
Consider a triangle divided into nine congruent triangles, with zero data on the boundary and a nonzero value at the interior vertex. For the corresponding Massopust interpolation surface with a common vertical factor $s$, B\'ar\'any and Verma~\cite[Corollary~4.10 and Theorem~4.11]{bv} obtained the value $3+\log_3 s$ for every $2/3<s<1$ and for almost every $s\in(1/3,1)$. We show that its Hausdorff and box dimensions both equal $3+\log_3|s|$ for every $1/3<|s|<1$.

For the square grid the branch functions can have a mixed term $xy$, so the three-dimensional maps need not be affine. On a horizontal line this term is linear in $x$. Coding the level of the line gives a recursion to which a dimension bound for random graphs applies. The geometric difficulty is to find sufficiently many branches for which this bound is effective. We exhibit two-step rigidity on the square, construct two distinct words with identical level histories on the Massopust triangle, and count returns to the identity orientation in the four-map model. These constructions give the same dimension formula in different geometries.

Throughout, $I=[0,1]$ and $N$ is an integer. The symbol $\HH$ denotes the Hausdorff dimension, $\BB$ the box dimension, written only when the lower and the upper box dimensions agree, and $\Gr f$ the graph of $f$. We use FIS for a fractal interpolation surface, identified with its defining function $f$, and write $G=\Gr f$ for its graph. By \emph{bilinear} we mean affine in each variable separately. Our dimension conventions are given in Section~\ref{sec:prelim}.

\subsection{The surfaces}\label{sec:classes}
For a constant vertical scaling factor $s$, the three classes of interpolation surfaces considered here are graphs of continuous functions $f$ on a square or a triangle satisfying equations of the form
\begin{equation}\label{intro:eq}
 f(U_ip)=\phi_i(p)+s\,f(p),
\end{equation}
where the polynomials $\phi_i$ are determined by the data, the chosen maps and $s$. In a subdivision of \emph{order} $N$, the maps $U_i$ take the domain onto $N^2$ cells by similarities of ratio $1/N$ in the original square or equilateral triangle.

\emph{(a) Square grid.} The construction of~\cite{malysz} assigns values $Z_{ij}$ at $(i/N,j/N)$, $N\ge2$. In $U_{ij}(x,y)=(l_i(x),v_j(y))$ with $v_j=l_j$ the affine branches $l_i$ map $I$ onto successive grid intervals with alternating orientations, starting with increasing $l_0$. The corner conditions determine the bilinear terms in~\eqref{intro:eq}. The resulting interpolant is continuous for arbitrary data (Section~\ref{sec:sq-def}).

\emph{(b) Massopust triangles.} Subdivide the equilateral triangle $\Delta$ into $N^2$ congruent triangles by lines parallel to its sides, $N\ge3$. The boundary data vanish and the forcing is affine~\cite{massopust,bv}. We use the orientation rule of Definition~\ref{def:tri} throughout, including its convention for ties. The second coordinate $t\in I$, called the level, is the height above the base divided by the altitude of $\Delta$ (Section~\ref{sec:tri-def}).

\emph{(c) Geronimo--Hardin triangles.} Here $N=2$. Joining the midpoints gives four subtriangles. The six data values are at the vertices and midpoints~\cite{gh} (Section~\ref{sec:gh-def}).

In (a) and (b) we also allow a Lipschitz function $s:I\to\R$ with $0<|s(t)|<1$ on $I$. If $U_ip=(x,t)$, the vertical factor is $s(t)$. On the square this rule applies to the normalized interpolant $F=f-P_Z$ in~\eqref{raw}.

\subsection{Main results}\label{sec:results}
\begin{maintheorem}[Constant vertical scaling factor]\label{thm:A}
Let $0<|s|<1$. In each of the following models let $G$ be the graph of the interpolant with common constant vertical factor $s$. Assume the indicated nondegeneracy condition.
\begin{enumerate}
\item[\textup{(a)}] \emph{Bilinear FIS on the square, $N\ge2$.} The interpolation points do not all lie on the graph of a single polynomial $c_0+c_1x+c_2y+c_3xy$.
\item[\textup{(b)}] \emph{Massopust FIS with zero boundary data, $N\ge3$.} At least one interior vertex has nonzero height.
\item[\textup{(c)}] \emph{Four-map Geronimo--Hardin FIS, $N=2$.} The six interpolation points are not coplanar.
\end{enumerate}
Then
\begin{equation}\label{intro:constant}
 \HH G=\BB G=\max\{2,\,3+\log_N|s|\}=
 \begin{cases}3+\log_N|s|,& 1/N<|s|<1,\\ 2,& 0<|s|\le1/N.\end{cases}
\end{equation}
In each model, if the indicated nondegeneracy condition fails, both dimensions equal two.
\end{maintheorem}
The degenerate interpolants are the bilinear polynomial in (a) and planar triangles in (b) and (c), by substitution and uniqueness. At $s=0$ the interpolants are piecewise bilinear or affine and both dimensions equal two for all data.

For (a) the box dimension is given in~\cite[Theorem~2]{malysz}. For the Massopust construction~\cite{massopust} in (b) and the four-map model in (c), the box formula follows from Geronimo and Hardin~\cite[Theorems~2.1 and~2.2, Corollary~4.2]{gh}. Both signs of $s$ are allowed. Theorem~\ref{thm:A} gives the matching Hausdorff dimension for $0<|s|<1$.

For a nonzero constant $s$ we have $3+\log_N|s|=1+\log_N(N^2|s|)$. For the scaling functions in Theorem~\ref{thm:B} the growth rate of a transfer operator takes the place of $N^2|s|$. Let $v_i$ be the map by which the cell $i$ acts on the level. On the square grid these are the maps $v_j=l_j$, each for $N$ cells. On the triangle of Massopust they are the maps $t\mapsto(j+t)/N$ and $t\mapsto(j+1-t)/N$ with $0\le j<N$, for $N-j$ and $N-j-1$ cells, respectively. The \emph{transfer operator} acts on the continuous functions on $I$ by
\[
 (\cT g)(t)=\sum_i\bigl|s(v_i(t))\bigr|\,g\bigl(v_i(t)\bigr),
\]
where the sum is over the $N^2$ cells, and its \emph{growth rate} is $\Lambda=\lim_{k\to\infty}\|\cT^k\one\|_\infty^{1/k}$, which is also the spectral radius of $\cT$ (Section~\ref{sec:transfer}).

\begin{maintheorem}[Vertical scaling functions]\label{thm:B}
Let $s:I\to\R$ be Lipschitz with $0<|s(t)|<1$ for all $t\in I$. Suppose that one of the following holds.
\begin{enumerate}
\item[\textup{(a)}] $G$ is the graph of a bilinear FIS on the square grid of order $N\ge2$ with vertical scaling factor $s(y)$ at $(x,y)$. Let $P_Z$ be the bilinear polynomial matching the four corner values and put $z_{ij}=Z_{ij}-P_Z(i/N,j/N)$. Two normalized heights differ in at least one row $y=j/N$. Equivalently, $z_{ij}\ne z_{0j}$ for some $0\le j\le N$ and $1\le i\le N$.
\item[\textup{(b)}] $G$ is the graph of a Massopust FIS of order $N\ge3$ with vertical factor $s(t)$ at $(x,t)$. Its data vanish on $\partial\Delta$, and the data value at some interior vertex is not zero.
\end{enumerate}
Then
\[
 \HH G=\BB G=\max\{2,\,1+\log_N\Lambda\},
\]
where $\Lambda$ is the growth rate of the transfer operator of the surface.
\end{maintheorem}

\noindent\emph{Interchanging the coordinates.}
For a factor $s(x)$, Theorem~\ref{thm:B}\,(a) holds with variation in a vertical column $x=i/N$, that is, $z_{ij}\ne z_{i0}$ for some $0\le i\le N$ and $1\le j\le N$. Indeed, $(x,y)\mapsto(y,x)$ transposes the normalized table, preserves both dimensions and leaves the transfer operator unchanged.

The equation for the surface uses $s$ whereas the transfer operator uses $|s|$. By Lemma~\ref{weights}, summing the minimum absolute vertical factor of each of the $N^{2k}$ cell words of length $k$ gives a quantity comparable to $\Lambda^k$, with constants independent of $k$. The same holds for the maxima. In particular
\[
 N^2\min_I|s|\le \Lambda\le N^2\max_I|s| .
\]
For constant $s$ we have $\Lambda=N^2|s|$, so Theorem~\ref{thm:B} gives the nondegenerate cases of Theorem~\ref{thm:A}\,(a) and~(b). On the square take $z_{ij}\ne0$. If $z_{ij}\ne z_{0j}$, apply (a) of Theorem~\ref{thm:B} directly. Otherwise $z_{0j}\ne z_{00}=0$, so interchange the coordinates. We prove Theorem~\ref{thm:A}\,(c) separately in Section~\ref{gh:model}.

\begin{maintheorem}[Box dimension for arbitrary square data]\label{thm:C}
Let $G=\Gr f$ for a bilinear FIS of order $N\ge2$ on the square, with a Lipschitz vertical factor $s(y)$ satisfying $0<|s(y)|<1$ on $I$. Let $z$ and $\Lambda$ be the normalized table and the growth rate in Theorem~\ref{thm:B}\,(a). The table $z$ is arbitrary subject to the normalization.
\begin{enumerate}
\item[\textup{(a)}] If $\Lambda\le N$, then $\HH G=\BB G=2$. If $\Lambda>N$, then
\[
 \BB G=\begin{cases}2,&\text{if $f$ is Lipschitz},\\ 1+\log_N\Lambda,&\text{otherwise}.\end{cases}
\]
\item[\textup{(b)}] Suppose $\Lambda>N$ and some $z_{ij}\ne0$. If $s$ is affine or if $\sum_{j=0}^{N-1}|s(v_j(t))|$ is constant on $I$, then $\BB G=1+\log_N\Lambda$.

\end{enumerate}
\end{maintheorem}
If every normalized row is constant, then $f(x,y)-P_Z(x,y)=g(y)$ for some $g$. Thus $G$ is the image of $I\times\Gr g$ under the bi-Lipschitz shear $(x,y,z)\mapsto(x,y,z+P_Z(x,y))$. When $\Lambda>N$ and $s$ is nonconstant, our method leaves the Hausdorff dimension of the non-Lipschitz product case unresolved. Example~\ref{sq:counterexample} has nonzero normalized data and $\Lambda>N$ but a Lipschitz interpolant.

\paragraph{Typical sections and optimization (overview of Theorem~\ref{thm:D}).}
In the final family of Section~\ref{sec:typical}, $\HH G$ can be arbitrarily close to three. The levels with non-Lipschitz horizontal sections form a dense $G_\delta$ set of Lebesgue measure zero, yet the graph over these levels has the same Hausdorff dimension as $G$ (Corollary~\ref{cor:exceptional-levels}).

Assume the hypotheses of Theorem~\ref{thm:B}\,(a), with scaling $s(y)$ and variation in a normalized row. If $\min_I|s|>1/N$, then for Lebesgue-almost every $y$,
\[
 \HH\Gr f(\cdot,y)=\BB\Gr f(\cdot,y)=2+\int_0^1\log_N|s(t)|\,dt.
\]
This can be strictly less than $\HH G-1$ even for an affine factor. For $\Lambda>N$, take an admissible law $\pi$ on blocks of length $\ell$, let $\eta$ be its level distribution and $\lambda(\eta,\ell)$ the mean of $\log_N|s|$ per digit. For $\eta$-almost every level the section has dimension $2+\lambda(\eta,\ell)$ and
\[
  \HH G=\sup_{(\ell,\pi)\ \mathrm{admissible}}\bigl\{2+\lambda(\eta,\ell)+H_N(\pi)/\ell\bigr\}.
\]
Here $H_N$ denotes entropy in base $N$. Section~\ref{sec:typical} specifies the admissible laws.

\paragraph{Where the main results are proved.}
Section~\ref{sec:statement} proves the square cases of Theorems~\ref{thm:A} and~\ref{thm:B}, then Theorem~\ref{thm:C}. We state and prove Theorem~\ref{thm:D} in Section~\ref{sec:typical} after defining admissible block laws. Section~\ref{tri:model} proves Theorems~\ref{thm:B}\,(b) and~\ref{thm:A}\,(b), and Section~\ref{gh:model} proves Theorem~\ref{thm:A}\,(c).

Section~\ref{sec:weierstrass} gives two applications. The products of tents and of cosines both yield dimension $\max\{2,3+\log_b|s|\}$ for every integer $b\ge2$ and $0<|s|<1$, by different arguments.

\subsection{Examples}\label{sec:intro-examples}
\begin{enumerate}
\item[1.] The $2\times2$ grid in~\cite[Example~1]{malysz} has height one at the centre and zero elsewhere (read $(1/2,1,0)$ for $(1/2,2,0)$). We study it in Section~\ref{sec:model}. In~\cite[Example~2, Fig.~5(c)]{malysz} the bottom row of another $2\times2$ grid has heights $1,4,6$. The midpoint height exceeds the affine value $7/2$ by $1/2$, so the data are not bilinear. At $s=0.9$ Theorem~\ref{thm:A}\,(a) gives both dimensions as $3+\log_2(0.9)\approx2.848$.
\item[2.] For the central peak with $s(y)=\pm(1/2+y/4)$ the dimension is $2+\log_2(5/4)$ by Example~\ref{ex:even} and Theorem~\ref{thm:B}\,(a).
\item[3.] The nine-map triangle of the opening paragraph has dimension $3+\log_3|s|$ throughout $1/3<|s|<1$.
\item[4.] In case (c), give one midpoint height one and all other nodes height zero. At $s=\pm1/\sqrt2$ both dimensions are $5/2$. For equal nonzero midpoint heights and zero vertex data, \cite[Theorems~1.4 and~1.5]{bv} give the value $3+\log_2 s$ on $[(1+\sqrt5)/4,1)$ and off a set of Hausdorff dimension zero in $(1/2,1)$.
\end{enumerate}

\subsection{The method}\label{sec:outline}
A horizontal section has two roles in the proof. Its level determines the coefficients of a one-dimensional recursion. The distribution of levels then determines how much the sections contribute to the dimension of the surface. The one-peak example in Section~\ref{sec:model} illustrates the first step.

Group the retained blocks into rows according to their action on the level. The columns in a row give the branches of the recursion. We need two columns with the same vertical factor but different slopes in the horizontal variable. This is the geometric part of the proof. The pair comes from Lemma~\ref{rigidity} on the square, from two words with the same level history in Lemma~\ref{tri:meeting} on the Massopust triangle, and from a return to the original orientation followed by a choice of two endings in Section~\ref{sec:gh-proof}.

The choice of row probabilities is equally important. Give each row probability proportional to the sum of its column weights. In Proposition~\ref{weighted} the entropy of this law enters the section estimate with a minus sign. Slicing adds it back, giving the lower bound $1+\log_q S$, where $1/q$ is the horizontal contraction ratio and $S$ is the total retained weight.

For Proposition~\ref{weighted} we need a positive slope gap uniform over all environments at each fixed block length. Its size does not enter this lower bound, so it may tend to zero as the length increases. The remaining task is to retain enough weight. For $\Lambda>N$, the \hyperlink{block-est}{block bound} in Section~\ref{sec:scheme} shows why a fixed multiplicative loss in the weight and a bounded number of extra letters do not affect the limiting dimension.

\subsection{Related results}\label{sec:related}
Fractal interpolation functions were introduced by Barnsley~\cite{barnsley}, and fractal interpolation surfaces on triangular domains by Massopust~\cite{massopust} and by Geronimo and Hardin~\cite{gh}. The bilinear construction on uniform square grids in case~(a) and the corresponding Minkowski (box) dimension for a constant vertical factor were given in~\cite[Definition~1 and Theorem~2]{malysz}. Bouboulis and Dalla~\cite{bd} constructed surfaces from fractal interpolation functions and obtained a lower bound for their box dimension.

\emph{The square grid.} Metzler and Yun~\cite{my} constructed continuous interpolants with variable scaling and bounded the box dimension of their graphs. Ruan and Xu~\cite[Theorems~3.1 and~4.1]{ruan} recovered the construction in a general framework and studied bilinear surfaces. For constant $s$ of either sign, Kong, Ruan and Zhang~\cite[Remark~3.3 and Theorem~3.8]{krz} give the box formula with $\gamma=N^2|s|$. Their bilinear scaling assumption excludes general Lipschitz functions $s(y)$. Liang and Ruan~\cite{liang} studied recurrent surfaces under a uniform-sum hypothesis. Jiang~\cite[Theorem~4.4]{jiang} relates box dimension to oscillations and a matrix growth rate $\rho_S$. For positive $s$ we identify $\rho_S=\Lambda$ (Remark~\ref{sec:jiang}). Our Hausdorff lower bound uses horizontal sections and variation along a normalized row.

\emph{The triangles.} For constant $s$ the surfaces are self-affine~\cite{massopust,gh}. For Massopust triangles, under nondegeneracy assumptions on the data, B\'ar\'any and Verma~\cite[Theorem~1.1]{bv} obtain the Hausdorff dimension for almost every vector of branch factors in a data-dependent region. The equal-factor case of Theorem~\ref{thm:A} lies on a diagonal of measure zero. For common factors see the opening paragraph and Example~4 above.

Rapaport~\cite[Theorem~1.9]{rapaport} proves equality of the Hausdorff and Lyapunov dimensions for self-affine measures in $\R^3$ under strong irreducibility, proximality and the strong open set condition, assuming the maps have no common fixed point. In both triangular models with a common constant factor, each linear part sends $(0,0,t)$ to $(0,0,st)$. Since $s\ne0$, the vertical line has a singleton orbit, which rules out strong irreducibility. On the square the maps need not even be affine. For the one-peak example of Section~\ref{sec:model}, the last coordinate of the lower left branch at input height zero is $xy$, which cannot agree with an affine function at all four corners of $I^2$.

In the nine-map case the proof of~\cite[Theorem~4.11]{bv} uses a one-dimensional projection of the Furstenberg measure. Merging coincident first-level maps leaves three similarities. For $1/3<s<1$, Kittle and Kogler~\cite[Theorem~1.1]{kk} give the dimension of this projection in terms of random walk entropy, which equals the entropy of the weights in the absence of exact overlaps in the reduced system. Our argument uses horizontal sections and requires no separation in that system. It also covers negative common factors and all Massopust grids of order $N\ge3$.

\emph{Random sections.} The level of a section determines the environment for a scalar recursion. The earlier work~\cite{malysz-nfif} considers linear images of deterministic graphs of vector-valued interpolation functions on an interval.

\emph{Weierstrass functions.} For cosine products we apply the dichotomy of Ren and Shen~\cite{renshen} to pairs of consecutive terms. For $s>0$ Shen's theorem~\cite{shen} suffices. Section~\ref{sec:w-cos} also gives a proof using Iuzhakov's arbitrary-phase theorem~\cite{iuzhakov}.

\paragraph{Relation to the earlier preprint.}
The constant-factor results and the geometric constructions build on~\cite[Sections~1 and~3--6]{combined}. Here the square analysis includes negative nonconstant factors, the box dichotomy of Theorem~\ref{thm:C} and the section formulae of Theorem~\ref{thm:D}. Section~\ref{sec:setting} states the random graph input from~\cite[Theorem~1(b)]{combined}. The same result is proved in~\cite[Theorem~1(b)]{recursions}. The two papers also share the slicing argument and the weighted section estimate. We prove Lemma~\ref{slicing} and Proposition~\ref{weighted} here in the notation of this paper.

\section{Horizontal sections and block estimates}\label{sec:sections}
\subsection{Notation}\label{sec:prelim}
For a nonempty bounded set $E\subset\R^d$ and $\varepsilon>0$ let $\cN_\varepsilon(E)$ count the cubes $\varepsilon(a+[0,1)^d)$, $a\in\Z^d$, that meet $E$. The lower and upper limits of $\log\cN_\varepsilon(E)/\log(1/\varepsilon)$ as $\varepsilon\downarrow0$ are denoted by $\loB E$ and $\upB E$. If $\varepsilon\le\delta\le M\varepsilon$ for an integer $M\ge2$, each $\delta$-cube meets at most $(M+1)^d$ cubes of the $\varepsilon$-grid in $\R^d$. The reverse count is at most $2^d$. Thus geometric sequences of mesh sizes suffice. We use the maximum metric and the inequalities $\HH E\le\loB E\le\upB E$. These three dimensions are invariant under bi-Lipschitz maps. In particular we may add a Lipschitz function $h$ to an interpolant by applying the shear $(p,z)\mapsto(p,z+h(p))$ to its graph. The inverse uses $-h$.

We write $\osc_Q f=\sup_Q f-\inf_Q f$, $\Lip(f)$ for the least Lipschitz constant and $\one$ for the constant function with value one. Logs without a base are natural. For a word $w=i_1\cdots i_k$, the associated map is $v_w=v_{i_1}\circ\cdots\circ v_{i_k}$. We use the same order for $l_w$ and $U_w$. The empty word acts as the identity. We write $w_{\le m}=i_1\cdots i_m$ and $w_{>m}=i_{m+1}\cdots i_k$ for $0\le m\le k$.

\subsection{A motivating computation}\label{sec:model} We give the general section estimates in Section~\ref{sec:setting} and the square construction in Section~\ref{sec:sq-def}.
First we use the one-peak square to show how a section at one level determines a section at another.

Let $s$ be a constant with $0<|s|<1$, let $T(x)=1-|2x-1|$ be the tent map of $I$, and let $T^k$ denote its $k$-fold iterate. The series
\[
 f(x,y)=\sum_{k=0}^{\infty}s^k\,T^{k+1}(x)\,T^{k+1}(y)
\]
converges uniformly on $I^2$, and its sum is a continuous function which satisfies
\[
 f(x,y)=T(x)\,T(y)+s\,f(Tx,Ty)\qquad((x,y)\in I^2).
\]
The function $T(x)T(y)$ is bilinear on each of the four cells, equals one at the centre and vanishes at the other nodes. Hence it is the function $\Phi_Z$ of Definition~\ref{def:table} for the one-peak data, and $P_Z=0$. By uniqueness in Theorem~\ref{main}\,(i), $f$ is the one-peak interpolant of Section~\ref{sec:intro-examples}. Let $l_0(x)=x/2$ and $l_1(x)=1-x/2$ be the inverse branches of $T$. Apply the recursion twice at the point $x=l_{i_1}l_{i_2}x'$. Since $Tx=l_{i_2}x'$ and $T^2x=x'$, we get, for $i_1,i_2\in\{0,1\}$ and $x',y\in I$,

\begin{equation*}
 f(l_{i_1}l_{i_2}x',y)=T(y)\,l_{i_2}(x')+s\,T(Ty)\,x'+s^2f(x',T^2y).\tag{$*$}
\end{equation*}
Write $A+Bx'=T(y)l_{i_2}(x')+sT^2(y)x'$. The graph over $l_{i_1}l_{i_2}(I)$ at level $y$ is the image of the section graph at $T^2y$ under
\[
 (x',z)\longmapsto(l_{i_1}l_{i_2}x',A+Bx'+s^2z).
\]
If $y=l_{j_1}l_{j_2}(T^2y)$, then $T(y)=l_{j_2}(T^2y)$. We call a pair of level digits a row and a pair of horizontal digits a column. For each fixed column $i_1i_2$, the coefficients $A,B$ are therefore determined by the row $j_1j_2$ and the next level $T^2y$. Each iteration of $(*)$ drops one row from the code of $y$. Independent identically distributed rows give the stationary environment of Section~\ref{sec:setting}. To obtain horizontal maps $x'\mapsto(c+x')/4$ as in~\eqref{randomrec}, we keep the increasing columns $00$ and $11$, with digits $c=0$ and $c=2$, respectively.

\emph{Slopes.} For the two columns formula $(*)$ reads
\begin{align*}
 f\bigl(\tfrac{x'}4,y\bigr)&=\bigl(\tfrac12T(y)+s\,T(Ty)\bigr)x'+s^2f(x',T^2y),\\
 f\bigl(\tfrac{2+x'}4,y\bigr)&=T(y)+\bigl(-\tfrac12T(y)+s\,T(Ty)\bigr)x'+s^2f(x',T^2y).
\end{align*}
Both vertical factors are $s^2$. The slopes of the affine terms differ by $T(y)\ge1/2$ for $y\in J=[1/4,3/4]$. With $q=4$, the inequality $s^2>1/q$ is equivalent to $|s|>1/2$.

For the sharp estimate suppose $|s|>1/2$. Apply the recursion $k\ge2$ times as in Lemma~\ref{iterated}, with $k$ even if $s<0$. Put $q=2^k$. Exactly $2^{k-1}$ column words are increasing, since changing the first bit reverses orientation. Keep all of them. As rows keep the $2^{k-1}$ words $w$ with $l_w(I)\subset J$. Their images $l_w(J)$ lie in the interiors of distinct grid intervals, giving condition \textup{(b)} of Proposition~\ref{weighted} with $Y=J$.

For the columns $00u$ and $11u$, where $u=0^{k-2}$, substitute $l_u(x')=2^{-(k-2)}x'$ into the preceding two formulas. The common remaining term cancels, so the slopes differ by $2^{-(k-2)}T(y)\ge 2^{-(k-1)}$. Every vertical factor equals $|s|^k>q^{-1}$. With these weights in~\eqref{weighted:lower}, we have $S=2^{2k-2}|s|^k$ and $S/|\cR|=(2|s|)^k/2>1$ for large $k$. Proposition~\ref{weighted} gives
\[
         \HH\Gr f\ge 1+\log_{2^k} S=3+\log_2|s|-2/k .
\]
The loss $2/k$ consists of $\log_q2=1/k$ from keeping half the columns in each section and another $1/k$ from keeping half the rows. Letting $k\to\infty$ gives $\HH\Gr f\ge3+\log_2|s|$, matching the upper box bound of Section~\ref{sec:upper}.

\subsection{Two estimates for sections}\label{sec:setting}
We use a slicing lemma for the weighted bound below, for the optimization in Theorem~\ref{thm:D} and for the product of cosines. We then derive the weighted bound directly from the random graph dimension formula.

\begin{lemma}[Slicing, {\cite[Lemma~2.1]{combined}}]\label{slicing}
Let $\prj:\cX\to\cY$ be a Lipschitz map between metric spaces, $G\subset\cX$ and $\mu$ a Borel probability measure on $\cY$. Suppose that $\HH(G\cap\prj^{-1}(y))\ge\asec>0$ on a Borel set of full $\mu$-measure. Assume that on a Borel set of positive $\mu$-measure we have $\mu(B(y,r))\le C r^{\alev}$ for $0<r<r_0$, with common $C,r_0,\alev>0$ and closed balls. Then $\HH G\ge\asec+\alev$.
\end{lemma}
\begin{proof}
Let $Y_0$ be the set in the mass bound and put $L=\max\{1,\Lip(\prj)\}$. If $\HH G<t+\alev$ for some $0<t<\asec$, take for each $n$ a countable cover by balls of positive radii $r_{nj}<\min\{1/n,r_0/(2L)\}$ with $\sum_j(2r_{nj})^{t+\alev}<2^{-n}$. Whenever the projection of a ball meets $Y_0$, take a closed ball $V_{nj}$ of radius $2Lr_{nj}$ centred at such a point. Otherwise take $V_{nj}=\varnothing$. Since $\mu(V_{nj})\le C(2Lr_{nj})^{\alev}$, we get
\[
 \int_{Y_0}\sum_j(2r_{nj})^t\mathbf{1}_{V_{nj}}\,d\mu
 \le C L^{\alev}2^{-n}.
\]
The integrands tend to zero almost everywhere on $Y_0$ by summability. For each $y\in Y_0$, the balls indexed by $j$ with $y\in V_{nj}$ cover $G\cap\prj^{-1}(y)$. Indeed, if a ball meets this fibre, its projection contains $y$ and has diameter at most $2Lr_{nj}$. Since the radii are less than $1/n$, $\mu$-almost every fibre over $Y_0$ has zero $t$-dimensional Hausdorff measure. This contradicts $t<\asec$, because $Y_0$ has positive measure.
\end{proof}

Fix an integer $q\ge2$, a nonempty finite row set $\cR$ and the left shift $(\sigma e)_n=e_{n+1}$ on $E=\cR^{\Z}$ with the product topology and its Borel $\sigma$-algebra. An environment is a sequence $e=(e_n)_{n\in\Z}\in E$. Given the current row $e_0=j$, the set of available columns is a finite set $\cC_j$ of cardinality at least two. The digits $c_i(e)\in\{0,\ldots,q-1\}$, $i\in\cC_{e_0}$, are measurable in $e$ and distinct in each environment. Set
\[
 l_{e,i}(x)=\frac{c_i(e)+x}{q},\qquad
 K_e=\left\{\sum_{n\ge0}q^{-n-1}c_{i_n}(\sigma^ne):i_n\in\cC_{e_n}\right\}.
\]
We use the following conditions, with constants independent of the environment.
\begin{enumerate}
\item[\textup{(i)}] \emph{Recursion.} The functions $F_e:I\to\R$ are jointly measurable in $(e,x)$, uniformly bounded by $C_F$, and satisfy, for all $x\in I$ and all $i\in\cC_{e_0}$,
\begin{equation}\label{randomrec}
 F_e(l_{e,i}x)=A_i(e)+B_i(e)x+d_i(e)F_{\sigma e}(x)
\end{equation}
with measurable coefficients.
\item[\textup{(ii)}] \emph{Domination.} For fixed constants $d_-,d_+$ and every $i\in\cC_{e_0}$ we have $1/q<d_-\le d_i(e)\le d_+<1$.
\item[\textup{(iii)}] \emph{Slope gap.} For a fixed $\Gamma>0$, there are two columns $i,i'\in\cC_{e_0}$, possibly depending on $e$, such that
\begin{equation}\label{section:block-gap}
             d_i(e)=d_{i'}(e),\qquad |B_i(e)-B_{i'}(e)|\ge\Gamma .
\end{equation}
\end{enumerate}

\begin{randomgraph}[{\cite[Theorem~1(b)]{combined}}, special case]\label{rg}
Equip the rows with a Bernoulli law $\PP$ giving each row positive probability. Assume \textup{(i)} and \textup{(ii)} for every $e$ and suppose there is a measurable set of positive probability on which \textup{(iii)} holds. Write
\[
 D(e)=\sum_{i\in\cC_{e_0}}d_i(e),\qquad p=\int\log_q D(e)\,d\PP(e).
\]
If $p>0$, then for almost every $e$,
\begin{equation}\label{eq:graphinput}
 \HH\Gr(F_e|_{K_e})=\BB\Gr(F_e|_{K_e})=1+p .
\end{equation}
\end{randomgraph}
\begin{proof}[Verification of the hypotheses]
\emph{Rows, columns and coding.}
In~\cite[Theorem~1(b)]{combined}, (E1) requires a two-sided shift of independent rows with a common strictly positive law on a finite alphabet. This is precisely $(E,\PP,\sigma)$. In (E2) the active subset of a finite label set, its distinct base-$q$ digits and its probability vector must depend measurably on $e$. At least two labels must be active, with their probabilities uniformly bounded away from zero. Take $\bigcup_j\cC_j$ as label set and $\cC(e)=\cC_{e_0}$ as active set. Use the given digits and assign each active label probability $1/|\cC(e)|\ge1/q$.

In (E3) the labels at successive shifts $\sigma^ne$ are drawn independently for fixed $e$. The coded point is the sum defining $K_e$. Its law has support $K_e$ since every allowed cylinder has positive probability and the coding is continuous on the compact space of allowed sequences. Any admissible column probabilities give the same support. Joint measurability, uniform boundedness, the recursion with measurable coefficients and domination are exactly (i) and (ii) above.

\emph{Separation of tilts.}
Writing \eqref{randomrec} for $F_e(x)+tx$ transforms the slope parameter $t$ by $S_{e,i}(t)=(B_i(e)+t/q)/d_i(e)$. The cited condition (iii) requires a symmetric compact interval $J_*$ containing $[-2qC_F,2qC_F]$, invariant under every active $S_{e,i}$. On an event of positive probability, for every $t\in J_*$, two compositions along active words of a fixed length $L$ must send $t$ at least $\gamma>0$ apart. The bound $2qC_F$ covers the secant slopes for codes with different first digits and identical tails, since their horizontal distance is at least $1/q$. Subtracting \eqref{randomrec} at $x=0,1$ gives $|B_i(e)|\le 2(1+d_+)C_F$. Hence $|S_{e,i}(t)|\le(2(1+d_+)C_F+|t|/q)/d_-$. We may take $J_*=[-M,M]$ with
\[
 M=\max\left\{2qC_F,\ \frac{2(1+d_+)C_F}{d_--1/q}\right\}.
\]
On the event in (iii) above, equal denominators give $|S_{e,i}(t)-S_{e,i^\prime}(t)|\ge\Gamma/d_+$ for every $t$. Thus $L=1$ and $\gamma=\Gamma/d_+$ suffice.

\emph{Pressure.} Part (b) of the cited theorem gives both dimensions as $1+P/\log_2 q$ almost surely when $P>0$. Here
\[
 P=\int\log_2 D(e)\,d\PP(e)=(\log_2 q)\int\log_q D(e)\,d\PP(e)=p\log_2 q>0 .
\]
This proves~\eqref{eq:graphinput}. For a fixed row law the formula is independent of the column probabilities.
\end{proof}

\begin{prop}[Weighted section bound, {\cite[Proposition~2.2]{combined}}]\label{weighted}
Assume \textup{(i)--(iii)} for every $e$. Let $a_{ji}>0$ be constants such that
\begin{equation}\label{weighted:lower}
 d_i(e)\ge a_{ji}\qquad(e_0=j,\ i\in\cC_j),
 \qquad S=\sum_{j\in\cR}\sum_{i\in\cC_j}a_{ji}.
\end{equation}
Let $G\subset I^2\times\R$. Assume also the following conditions.
\begin{enumerate}
\item[\textup{(a)}] Each row has a level map $\psi_j:I\to I$ which is a similarity of ratio $1/q$.
\item[\textup{(b)}] There is a nonempty compact $Y\subset I$ such that $\psi_j(Y)$ are pairwise disjoint subsets of $Y$. Write $y(e)=\lim_{n\to\infty}\psi_{e_0}\circ\cdots\circ\psi_{e_{n-1}}(0)$.
\item[\textup{(c)}] For every $e$, $\{(x,y(e),F_e(x)):x\in K_e\}\subset G$.
\end{enumerate}
If $S>|\cR|$, then
\begin{equation}\label{weighted:dim}
                      \HH G\ge 1+\log_q S .
\end{equation}
\end{prop}
\begin{proof}
We choose the row probabilities so that the entropy lost in the section estimate is recovered by slicing.

Let $m_j=\sum_i a_{ji}$, take $\pi_j=m_j/S$ as the row probabilities and put $H_q(\pi)=-\sum_j\pi_j\log_q\pi_j$. By~\eqref{weighted:lower}, $D(e)\ge m_{e_0}$. Hence
\[
 p\ge\sum_j\pi_j\log_q m_j=\log_q S-H_q(\pi)
 \ge\log_q(S/|\cR|)>0.
\]
Let $\mu$ be the law of $y(e)$. By~\eqref{eq:graphinput} and \textup{(c)}, the section of $G$ at level $y$ has Hausdorff dimension at least $1+p$ on a Borel set of full $\mu$-measure. Indeed, by inner regularity choose compact sets $E_n$ of environments satisfying~\eqref{eq:graphinput} with $\PP(E_n)\to1$. The set $\bigcup_n y(E_n)$ has full $\mu$-measure and is Borel by continuity of $e\mapsto y(e)$. For a single row, $H_q(\pi)=0$, so $1+p\ge1+\log_q S$ already suffices.

Otherwise let $\Delta_0>0$ be the minimum distance between distinct sets $\psi_j(Y)$. Replacing $0$ in the definition of $y(e)$ by any point of $Y$ changes the $n$th approximant by at most $q^{-n}$ and places it in $Y$. Thus $y(e)\in Y$ by closedness. Two sequences first differing at position $m\ge0$ in their forward codes have levels at distance at least $\Delta_0 q^{-m}$. Hence
\[
 \mu(B(y(e),\Delta_0 q^{-n}))\le\prod_{m=0}^{n-1}\pi_{e_m}
                         =q^{-nH_q(\pi)+o(n)}
\]
almost surely by the strong law. For $0<\alpha<H_q(\pi)$ the product is at most $q^{-n\alpha}$ for all sufficiently large $n$. For each $n_0$ the set on which this holds for every $n\ge n_0$ is closed, being an intersection of finite unions of cylinders. These compact sets increase to a set of full measure. Fix one of positive probability. Interpolating between consecutive radii gives $\mu(B(y,r))\le(q/\Delta_0)^\alpha r^\alpha$ on its image for small $r$. Lemma~\ref{slicing} applied to projection onto the level now gives $\HH G\ge1+p+\alpha$. Let $\alpha$ tend to $H_q(\pi)$ and use the first display.
\end{proof}

\subsection{Transfer operators and word weights}\label{sec:transfer}
We write $r$ for the positive weight. In applications $r=|s|$, where $s$ is the signed vertical scaling function.

\begin{definition}[System of level maps]\label{def:levels}
Let $N\ge2$ be an integer. A \emph{system of level maps of order $N$} consists of a finite nonempty set $\cB$, whose elements are called \emph{cells}, of an affine map $v_i:I\to I$ with $|v_i'|=1/N$ for every $i\in\cB$, and of a Lipschitz function $r:I\to(0,1)$, the \emph{weight}. We write $\smin=\min_I r$ and $\smax=\max_I r$, so that $0<\smin\le\smax<1$. For a word $w=i_1\cdots i_k$ over $\cB$ the \emph{vertical contraction} of $w$ is the function
\begin{equation}\label{dw}
 d_w(t)=\prod_{m=1}^{k}r\bigl(v_{i_m\cdots i_k}(t)\bigr)\qquad(t\in I),
\end{equation}
and we put $d_w^-=\min_Id_w$ and $d_w^+=\max_Id_w$. The \emph{transfer operator} of the system acts on the space $C(I)$ of continuous real functions on $I$ by
\begin{equation}\label{transfer}
 (\cT g)(t)=\sum_{i\in\cB}r\bigl(v_i(t)\bigr)\,g\bigl(v_i(t)\bigr),
\end{equation}
and its \emph{growth rate} is
\begin{equation}\label{Lambda}
 \Lambda=\lim_{k\to\infty}\|\cT^k\one\|_\infty^{1/k}.
\end{equation}
\end{definition}
The factor with index $m$ in \eqref{dw} is the value of $r$ at the level which is reached from $t$ after the last $k-m+1$ letters of $w$ have been applied. In the equations which define our surfaces the vertical scaling function is evaluated at the level of the image point, and \eqref{dw} with the positive weight is the absolute vertical contraction along $w$.

We record three elementary facts. First, induction on $k$ gives
\begin{equation}\label{Tk}
 (\cT^kg)(t)=\sum_{|w|=k}d_w(t)\,g\bigl(v_w(t)\bigr),\qquad\text{in particular}\qquad
 \cT^k\one=\sum_{|w|=k}d_w .
\end{equation}
Second, the limit in \eqref{Lambda} exists. Indeed $\cT$ maps nonnegative functions to nonnegative functions, so $\cT^{k+m}\one=\cT^k(\cT^m\one)\le\|\cT^m\one\|_\infty\,\cT^k\one$. The sequence $\log\|\cT^k\one\|_\infty$ is therefore subadditive, and it is bounded below by $k\log(|\cB|\smin)$. Third, $|\cT^kg|\le\|g\|_\infty\cT^k\one$ for every $g\in C(I)$, so the operator norm of $\cT^k$ equals $\|\cT^k\one\|_\infty$ and the spectral radius formula gives $\operatorname{spr}(\cT)=\Lambda$. The same norm identity holds on $C(I,\mathbb C)$. We shall use only \eqref{Lambda}.

If several cells have the same level map, the sum in \eqref{transfer} may be written as a sum over the distinct level maps $v$, each taken with its multiplicity $m_v$:
\[
 (\cT g)(t)=\sum_{v}m_v\,r\bigl(v(t)\bigr)\,g\bigl(v(t)\bigr).
\]

\begin{lemma}[Word weights]\label{weights}
Consider a system of level maps of order $N$ and put
\[
 \Cd=\exp\bigl(\Lip(\log r)/(N-1)\bigr).
\]
\begin{enumerate}
\item[\textup{(i)}] For every word $w$ and all $t,t'\in I$ we have $|\log d_w(t)-\log d_w(t')|\le(\log\Cd)\,|t-t'|$. In particular $d_w^+\le\Cd\,d_w^-$.
\item[\textup{(ii)}] For every $k\ge1$,
\[
 \Cd^{-1}\Lambda^k\ \le\ \sum_{|w|=k}d_w^-\ \le\ \sum_{|w|=k}d_w^+\ \le\ \Cd\,\Lambda^k .
\]
\item[\textup{(iii)}] We have $\min_I\cT\one\le\Lambda\le\max_I\cT\one$. In particular $|\cB|\,\smin\le\Lambda\le|\cB|\,\smax$, and if $\cT\one=c\,\one$ for a constant $c$ then $\Lambda=c$.
\end{enumerate}
\end{lemma}
The function $\log r$ is Lipschitz because $r$ is Lipschitz and bounded below by $\smin>0$. The constant $\Cd$ does not depend on the length of the word. This is the reason why the minima $d_w^-$ can be used as weights in the lower bounds and the maxima $d_w^+$ in the upper bounds without changing the growth rate.

\begin{proof}
\emph{Step 1: distortion.} Let $w=i_1\cdots i_k$ and $t,t'\in I$. The map $v_{i_m\cdots i_k}$ is affine with derivative of absolute value $N^{-(k-m+1)}$. By \eqref{dw},
\begin{align*}
 |\log d_w(t)-\log d_w(t')|&\le\Lip(\log r)\sum_{m=1}^{k}N^{-(k-m+1)}|t-t'|\\
 &\le\frac{\Lip(\log r)}{N-1}\,|t-t'|=(\log\Cd)\,|t-t'|,
\end{align*}
because $\sum_{n\ge1}N^{-n}=1/(N-1)$. Since $|t-t'|\le1$, this gives $d_w(t)\le\Cd\,d_w(t')$ and hence $d_w^+\le\Cd\,d_w^-$.

\emph{Step 2: comparison of $\Lambda^k$ with the extreme values of $\cT^k\one$.} Fix $k$ and let $a_k$ and $b_k$ be the minimum and the maximum of $\cT^k\one$ on $I$. Since $\cT^k$ preserves inequalities between functions, $a_k\one\le\cT^k\one\le b_k\one$ implies by induction
\[
 a_k^{\,n}\,\one\le\cT^{kn}\one\le b_k^{\,n}\,\one\qquad(n\ge1).
\]
Taking the supremum norm, the root of order $kn$ and the limit $n\to\infty$ in \eqref{Lambda} we get $a_k\le\Lambda^k\le b_k$. For $k=1$ this is the first assertion of (iii). The second assertion follows from $|\cB|\smin\le\cT\one\le|\cB|\smax$, and the third from $a_1=b_1=c$.

\emph{Step 3: sums over words.} Let $t_0$ be a point at which $\cT^k\one$ attains its minimum $a_k$. By (i), \eqref{Tk} and Step~2,
\[
 \sum_{|w|=k}d_w^+\le\Cd\sum_{|w|=k}d_w(t_0)=\Cd\,a_k\le\Cd\,\Lambda^k .
\]
Similarly, if $t_1$ is a point at which $\cT^k\one$ attains its maximum $b_k$, then
\[
 \sum_{|w|=k}d_w^-\ge\Cd^{-1}\sum_{|w|=k}d_w(t_1)=\Cd^{-1}b_k\ge\Cd^{-1}\Lambda^k .
\]
The middle inequality in (ii) is trivial.
\end{proof}
\paragraph{Pressure.}
For a one-sided cell sequence $\mathbf i$ put $t(\mathbf i)=\lim_n v_{i_1}\circ\cdots\circ v_{i_n}(0)$ and $V(\mathbf i)=\log_N r(t(\mathbf i))$. If $\sigma$ is the left shift and $w$ the length-$k$ prefix, then
\[
  N^{\sum_{j=0}^{k-1} V(\sigma^j\mathbf i)}=d_w(t(\sigma^k\mathbf i)).
\]
Thus the partition sum obtained by taking the supremum on each cylinder lies between $\sum_{|w|=k} d_w^-$ and $\sum_{|w|=k} d_w^+$. By Lemma~\ref{weights} the base-$N$ topological pressure of $V$ on the full shift is $\log_N\Lambda$. The variational principle~\cite[Chapter~9]{walters} gives
\[
 \log_N\Lambda=\sup_m(h_m-\chi_m),\qquad \chi_m=-\int\log_N r(t(\mathbf i))\,dm(\mathbf i).
\]
Here $m$ ranges over shift-invariant probabilities on cell sequences and $h_m$ is entropy in base $N$. Theorem~\ref{thm:D} uses independent blocks of level digits.

The next lemma converts oscillation bounds on cells into a covering estimate for the graph. We use weights $\delta_w=d_w^+$ from Lemma~\ref{weights}, or $\delta_w=|s|^{|w|}$ for constant scaling. In the lemma $\Lambda$ may be any positive number satisfying the stated bound.

\begin{lemma}[From oscillations to cubes]\label{cubes}
Let $N\ge2$, let $\cB$ be a set of $N^2$ elements, and let a number $\delta_w>0$ be given for every word $w$ over $\cB$, with $\delta_w=1$ for the empty word. Suppose that there are numbers $\Lambda>0$ and $C_1$ such that $\sum_{|w|=m}\delta_w\le C_1\Lambda^m$ for all $m\ge0$. Let $g$ be a bounded real function on a bounded set $D\subset\R^2$. Suppose that for every $n\ge1$ the set $D$ is the union of nonempty sets $D_w$, indexed by the words $w$ of length $n$ over $\cB$, such that each $D_w$ is contained in a closed square of side $N^{-n}$ and
\begin{equation}\label{cubes:osc}
 \osc_{D_w}g\le C_0\sum_{m=0}^{n}\delta_{w_{\le m}}\,N^{-(n-m)},
\end{equation}
where $w_{\le m}$ denotes the word formed by the first $m$ letters of $w$ and the constant $C_0$ does not depend on $n$ and $w$. Then there is a constant $C$ such that for all $n\ge1$
\begin{equation}\label{cubes:bound}
 \cN_{N^{-n}}(\Gr g)\ \le\ C\,N^{2n}\sum_{m=0}^{n}\Bigl(\frac{\Lambda}{N}\Bigr)^{m}.
\end{equation}
Consequently $\upB\Gr g\le2$ if $\Lambda\le N$, and $\upB\Gr g\le1+\log_N\Lambda$ if $\Lambda>N$.
\end{lemma}
\begin{proof}
A word of length $m$ is the prefix $w_{\le m}$ of exactly $N^{2(n-m)}$ words $w$ of length $n$. Summing \eqref{cubes:osc} over the words of length $n$ we get
\[
 \sum_{|w|=n}\osc_{D_w}g\le C_0\sum_{m=0}^{n}N^{2(n-m)}\,N^{-(n-m)}\,C_1\Lambda^m=C_0C_1\,N^{n}\sum_{m=0}^{n}\Bigl(\frac{\Lambda}{N}\Bigr)^{m}.
\]
The part of $\Gr g$ over $D_w$ is contained in the product of a closed square of side $N^{-n}$ and of a closed interval of length $\osc_{D_w}g$. Each coordinate projection of the square has length at most $\sqrt{2}\,N^{-n}$ and meets at most three half-open grid intervals. Thus the square meets at most nine grid squares (at most four when its sides are parallel to the axes). A closed interval of length $\ell$ meets at most $2+N^n\ell$ half-open intervals of this grid. Hence the graph over $D_w$ meets at most $9\,(2+N^n\osc_{D_w}g)$ cubes, and
\[
 \cN_{N^{-n}}(\Gr g)\le18N^{2n}+9N^{n}\sum_{|w|=n}\osc_{D_w}g .
\]
This proves \eqref{cubes:bound}. If $\Lambda<N$ the sum in \eqref{cubes:bound} is bounded, and if $\Lambda=N$ it equals $n+1$. In both cases $\upB\Gr g\le2$. If $\Lambda>N$ the sum is at most $C(\Lambda/N)^n$, so that $\cN_{N^{-n}}(\Gr g)\le CN^n\Lambda^n$ and $\upB\Gr g\le1+\log_N\Lambda$.
\end{proof}

\paragraph{An increment estimate.}\hypertarget{increment}{}
Let $F:D\to\R$ be bounded on a nonempty bounded metric space $(D,d)$. For each cell $i$, let $\phi_i,s_i:D\to\R$ be Lipschitz and let $U_i:D\to D$ have Lipschitz constant at most $1/N$. Suppose that
\[
 F(U_i p)=\phi_i(p)+s_i(p)F(p),\qquad
 L=\max_i\big(\Lip(\phi_i)+\|F\|_\infty\Lip(s_i)\big)<\infty .
\]
Write $\Delta(p,p')=F(p)-F(p')$. Subtraction gives
\[
 |\Delta(U_i p,U_i p')-s_i(p)\Delta(p,p')|\le L d(p,p').
\]
For $U_{wi}=U_w\circ U_i$ set $\widehat d_\varnothing=1$, $E_\varnothing=0$ and
\[
 \widehat d_{wi}(p)=\widehat d_w(U_i p)s_i(p),\qquad
 \delta_w=\sup_D|\widehat d_w|,\qquad E_{wi}=E_w/N+L\delta_w .
\]
Then for $|w|=n$,
\[
 |\Delta(U_w p,U_w p')-\widehat d_w(p)\Delta(p,p')|
 \le E_w d(p,p'),\qquad
 E_w=NL\sum_{m=0}^{n-1}\delta_{w_{\le m}}N^{-(n-m)}.
\]
Indeed, apply the bound for $w$ to $U_i p,U_i p'$ and multiply the one-step error by $|\widehat d_w(U_i p)|$. This proves the inequality by induction. Expanding the recurrence gives the sum. Since $\osc_{U_wD}F\le E_w\operatorname{diam}D+2\|F\|_\infty\delta_w$, we obtain~\eqref{cubes:osc} for either sign of the factors.

\subsection{How the method is applied}\label{sec:scheme}
\emph{Signs.} In Sections~\ref{sec:statement} and~\ref{tri:model} let $d_w$ be the product~\eqref{dw} for $r=|s|$ and put $\varepsilon=\operatorname{sgn}s$. The recursion uses $\widehat d_w=\varepsilon^{|w|}d_w$. Since $s$ has constant sign, $|\widehat d_w|=d_w$. Thus Lemmas~\ref{weights} and~\ref{cubes} apply with the same weights for either sign. Projection onto the base gives $\HH G\ge2$.

\emph{The pair of columns.} We seek two increasing columns with a common level map, the same signed vertical factor and a gap between the slopes of their affine terms. The two words share a suffix on the square and a prefix on the triangles. On the square a prescribed row prefix ensures the gap in every environment for Proposition~\ref{weighted}. In Theorem~\ref{thm:D}\,(b) we use Theorem~\ref{rg}, so a gap on an event of positive probability suffices.

\emph{Blocks.} We verify the digit, separation and inclusion conditions of Proposition~\ref{weighted} in each geometry. For negative $s$ we choose even total lengths, including added letters.

\noindent\hypertarget{discard}{}\emph{Discarding small weights.} Among at most $M^k$ words, removing weights at most $(\rho/N)^k$ costs at most $(M\rho/N)^k$. Thus at least $cR^k/2$ remains for large $k$ when the original sum is at least $cR^k$ and $0<M\rho/N<R$.

\noindent\hypertarget{block-est}{}\emph{Block bound.} Fix $\Lambda>N$. For arbitrarily large $k$, suppose the hypotheses for the dimension bound in Proposition~\ref{weighted} hold, except possibly $S>|\cR|$. The target set $G_k$ may vary with $k$, provided $\HH G_k\le\HH G$. If for some integer $C\ge0$ and some $c>0$ independent of $k$,
\[
 q\le N^{k+C},\qquad |\cR|\le N^k,\qquad S\ge c\Lambda^k ,
\]
then $\HH G\ge1+\log_N\Lambda$. Indeed, for large $k$ we have $S\ge c\Lambda^k>N^k$, so \eqref{weighted:dim} gives
\[
 \HH G\ge1+\frac{k\log\Lambda+\log c}{(k+C)\log N}.
\]
Take $k\to\infty$ along the admissible lengths.

\section{Bilinear FISs on the square grid}\label{sec:statement}
Fix $N\ge2$ and put $x_i=i/N$ for $0\le i\le N$.

\subsection{Definition and statement}\label{sec:sq-def}
For general data, using the same orientation in every cell need not give a continuous interpolant. Early constructions assumed collinear data along each side~\cite[Section~1 and Remark~1]{malysz}. In the fold-out construction of~\cite{malysz} (terminology of~\cite{ruan,liang}), adjacent cells meet along the image of the same side of $I^2$. Alternating orientations thus give continuity for arbitrary data~\cite[Corollary~1]{malysz}. The branches are defined as follows.

\begin{definition}[Folding map]\label{def:fold}
The \emph{folding map} $T:I\to I$ is the continuous map which is affine on each interval $[x_i,x_{i+1}]$ and satisfies $T(x_i)=0$ for even $i$ and $T(x_i)=1$ for odd $i$. Its inverse branches are the maps
\begin{equation}\label{branches}
 l_i(x)=\frac{i+(1-\epsilon_i)/2+\epsilon_ix}{N},\qquad\epsilon_i=(-1)^i,\qquad0\le i<N .
\end{equation}
\end{definition}
Thus $l_i(I)=[x_i,x_{i+1}]$, $l_i^\prime=\epsilon_i/N$ and $T(l_ix)=x$ on $I$. For $0\le i<N-1$, $l_i$ and $l_{i+1}$ agree at $1$ for even $i$ and at $0$ for odd $i$. For $N=2$ this gives the tent map of Section~\ref{sec:model}.

The same maps act on both coordinates of the square. To keep the two roles apart we write $l_i$ when the map acts on the horizontal coordinate $x$ and $v_j$ when it acts on the level $y$. Thus $v_j=l_j$ as maps of $I$. A word $w=i_1\cdots i_k$ over $\{0,\ldots,N-1\}$ is called \emph{increasing} if $l_w$ is increasing, that is, if $\epsilon_{i_1}\cdots\epsilon_{i_k}=1$. In this case $l_w(x)=(c+x)/N^k$ for an integer $0\le c<N^k$.

The surface is determined by its values at the nodes of the grid. Two functions built from these values enter its equation. The first is the piecewise bilinear interpolant, which is the natural first approximation of the surface. The second is the bilinear polynomial through the four corner values. Subtracting this polynomial changes the graph by a shear, which does not affect the dimensions, and removes the part of the data whose interpolant is $P_Z$ by Theorem~\ref{main}\,(iv).

\begin{definition}[Data set, interpolants and normalized data]\label{def:table}
A \emph{data set} on the grid is a real table $Z=(Z_{ij})_{0\le i,j\le N}$. The \emph{interpolation points} are $(x_i,x_j,Z_{ij})$.
\begin{enumerate}
\item[\textup{(a)}] $\Phi_Z$ denotes the continuous function on $I^2$ which satisfies $\Phi_Z(x_i,x_j)=Z_{ij}$ for all $i,j$ and is bilinear on every cell. Explicitly, if $x=(i+\lambda)/N$ and $y=(j+\lambda')/N$ with $0\le i,j<N$ and $\lambda,\lambda'\in I$, then
\[
 \Phi_Z(x,y)=(1-\lambda)(1-\lambda')Z_{ij}+\lambda(1-\lambda')Z_{i+1,j}+(1-\lambda)\lambda'Z_{i,j+1}+\lambda\lambda'Z_{i+1,j+1}.
\]
\item[\textup{(b)}] $P_Z$ denotes the bilinear polynomial which takes the values of the data set at the four corners of $I^2$,
\[
 P_Z(x,y)=(1-x)(1-y)Z_{00}+x(1-y)Z_{N0}+(1-x)yZ_{0N}+xyZ_{NN}.
\]
\item[\textup{(c)}] The \emph{normalized data} are the numbers $z_{ij}=Z_{ij}-P_Z(x_i,x_j)$. They form a data set $z$ which vanishes at the four corners, and $\Phi_z=\Phi_Z-P_Z$.
\end{enumerate}
\end{definition}
The identity $\Phi_z=\Phi_Z-P_Z$ follows by comparing the node values on each cell. A bilinear polynomial interpolating the full table must agree with $P_Z$ at the four corners, which determine it uniquely. Conversely, $P_Z$ interpolates the full table precisely when all $z_{ij}$ vanish.

To test row variation in Theorem~\ref{thm:B}\,(a), compare each normalized height with the leftmost one in its row. The condition is
\begin{equation}\label{mix}
 z_{ij}\ne z_{0j}\quad\text{for some }0\le j\le N\text{ and }1\le i\le N .
\end{equation}
It holds if and only if the function $\Phi_z$ depends on $x$, because $\Phi_z$ is determined on every cell by its values at the nodes. Condition \eqref{mix} is used to find two columns with different slopes, in the same way as the factor $T(y)$ appeared in Section~\ref{sec:model}.

In~\cite{malysz} the vertical scaling factor is a constant. Following~\cite{my,ruan,krz,jiang} we allow it to vary over the square. In this section the factor depends only on the level, $s=s(y)$. A horizontal section then meets a single value of the vertical scaling function at each step, and the recursion for the sections keeps the form found in Section~\ref{sec:model}. The $N$ cells with the same second index $j$ share the level map $v_j$. The system of level maps of the grid therefore has $N^2$ cells and $N$ distinct level maps, each of multiplicity $N$.

\begin{definition}[Vertical scaling function and transfer operator of the grid]\label{def:pressure}
Let the \emph{vertical scaling function} $s$ be Lipschitz with $0<|s|<1$ on $I$. The system of Definition~\ref{def:levels} has cells $\cB=\{0,\ldots,N-1\}^2$, level maps $v_{(i,j)}=v_j$ and weight $r=|s|$. Write $\smin=\min_I r$ and $\smax=\max_I r$. The transfer operator is
\begin{equation}\label{transfer:sq}
 (\cT g)(y)=N\sum_{j=0}^{N-1}\bigl|s(v_j(y))\bigr|\,g\bigl(v_j(y)\bigr),
\end{equation}
and $\Lambda$ denotes its growth rate \eqref{Lambda}. We say that the system is \emph{supercritical} if $\Lambda>N$, \emph{critical} if $\Lambda=N$ and \emph{subcritical} if $\Lambda<N$. For either sign the interpolation equation \eqref{raw} uses $s$.
\end{definition}
The \emph{level word} of a cell word $(i_1,j_1)\cdots(i_k,j_k)$ is $w=j_1\cdots j_k$. Its absolute vertical factor at $y$ is the product $d_w(y)$ in~\eqref{dw} with weight $|s|$, independent of $i_1,\ldots,i_k$. Each level word of length $k$ thus corresponds to exactly $N^k$ words over $\cB$. We write $I_w=v_w(I)$ for the \emph{level interval} of $w$. The intervals $I_w$ with $|w|=k$ are the $N^k$ intervals of the grid of mesh $N^{-k}$, and distinct level words have distinct level intervals. Lemma~\ref{weights} gives
\begin{equation}\label{levelsums}
 \Cd^{-1}\Bigl(\frac{\Lambda}{N}\Bigr)^{k}\ \le\ \sum_{|w|=k}d_w^-\ \le\ \sum_{|w|=k}d_w^+\ \le\ \Cd\Bigl(\frac{\Lambda}{N}\Bigr)^{k},
\end{equation}
where the sums are over the level words of length $k$, and
\begin{equation}\label{Lambda:sq}
 N^2\smin\le\Lambda\le N^2\smax .
\end{equation}
For a constant factor $s$ of either sign we have $\cT\one=N^2|s|\,\one$ and therefore $\Lambda=N^2|s|$. The system is then supercritical if and only if $|s|>1/N$.

We can now state the result of this section.

\begin{theorem}[Bilinear FISs on the square grid]\label{main}
Let $Z$ be data on the grid of order $N\ge2$, let $s$ be Lipschitz with $0<|s|<1$ on $I$, and let $\Lambda$ be the growth rate in~\eqref{transfer:sq}.
\begin{enumerate}
\item[\textup{(i)}] \emph{Existence.} There is a unique continuous function $f:I^2\to\R$ such that
\begin{equation}\label{raw}
 f(x,y)=\Phi_Z(x,y)+s(y)\bigl(f(Tx,Ty)-P_Z(Tx,Ty)\bigr)\qquad((x,y)\in I^2).
\end{equation}
It satisfies $f(x_i,x_j)=Z_{ij}$ for all $0\le i,j\le N$.
\item[\textup{(ii)}] \emph{Dimension.} If the normalized data satisfy \eqref{mix}, then
\begin{equation}\label{dimension}
 \HH\Gr f=\BB\Gr f=\max\{2,\,1+\log_N\Lambda\}.
\end{equation}
\item[\textup{(iii)}] \emph{Constant vertical scaling factor.} For constant $s$ with $0<|s|<1$ we have $\Lambda=N^2|s|$, and
\[
 \HH\Gr f=\BB\Gr f=\max\{2,\,3+\log_N|s|\}
\]
whenever the normalized data are not all zero.
\item[\textup{(iv)}] \emph{Degenerate cases.} If $\Lambda\le N$, then $\HH\Gr f=\BB\Gr f=2$ for every data set. If the normalized data are all zero, then $f=P_Z$ and both dimensions equal two for every $s$ allowed above.
\end{enumerate}
\end{theorem}
We call $f$ the \emph{bilinear FIS} with the data set $Z$ and the vertical scaling function $s$. Substituting $(l_ix,v_jy)$ for $(x,y)$ in \eqref{raw} and using $T(l_ix)=x$ and $T(v_jy)=y$ we obtain the equivalent system of equations
\begin{equation}\label{cellform}
 f(l_ix,v_jy)=\Phi_Z(l_ix,v_jy)+s(v_jy)\bigl(f(x,y)-P_Z(x,y)\bigr)\qquad(0\le i,j<N,\ (x,y)\in I^2).
\end{equation}
The factor is evaluated at the image level. Here \emph{bilinear} refers to the forcing $\Phi_z$ on each cell in the normalized equation~\eqref{fixed}. In~\cite{ruan,krz} the term also requires $s$ to be affine on each grid interval. General Lipschitz $s$ fit the generalized affine model of~\cite{jiang}.

For constant $s$, the forcing $\Phi_Z(l_ix,v_jy)-sP_Z(x,y)$ is bilinear with the four corner values prescribed in~\cite[(2)--(3)]{malysz}. Part (iii) gives the Hausdorff counterpart of~\cite[Theorem~2]{malysz}. We include the existence proof to obtain the normalized equation~\eqref{fixed}.

When every normalized row is constant, $\Phi_z$ and hence $f-P_Z$ are independent of $x$ by uniqueness. For constant $s$ we can interchange the coordinates, explaining the weaker hypothesis in (iii).

For $s=0$, equation~\eqref{raw} gives $f=\Phi_Z$ and both dimensions are two.

\subsection{Existence and the equation for the sections}\label{sec:sq-exist}
\begin{proof}[Proof of Theorem~\ref{main}\textup{(i)}]
Put $F=f-P_Z$. Since $\Phi_z=\Phi_Z-P_Z$, equation \eqref{raw} for $f$ is equivalent to
\begin{equation}\label{fixed}
 F(x,y)=\Phi_z(x,y)+s(y)\,F(Tx,Ty)\qquad((x,y)\in I^2).
\end{equation}
The right side defines a map of the space $C(I^2)$ of continuous functions into itself which contracts the supremum norm by the factor $\smax<1$. Hence \eqref{fixed} has a unique continuous solution $F$, and $f=F+P_Z$ is the unique continuous solution of \eqref{raw}.

We check the values at the nodes. The map $(x,y)\mapsto(Tx,Ty)$ sends the four corners of $I^2$ to corners, and $\Phi_z$ vanishes at the corners. By \eqref{fixed} the largest of the four numbers $|F|$ at the corners is at most $\smax$ times itself, so $F$ vanishes at the corners. Every node $(x_i,x_j)$ is sent to a corner, and therefore \eqref{fixed} gives $F(x_i,x_j)=\Phi_z(x_i,x_j)=z_{ij}$, that is, $f(x_i,x_j)=Z_{ij}$.
\end{proof}

The shear adding $P_Z$ to the third coordinate is bi-Lipschitz on $I^2\times\R$, so $\Gr F$ and $\Gr f$ have the same dimensions. We use the signed products of Section~\ref{sec:scheme}.

The next lemma is the general form of formula $(*)$ of Section~\ref{sec:model}. For the empty word both vertical products are $1$.

\begin{lemma}[Equation for the sections]\label{iterated}
Let $n\ge1$, let $u$ be a word of length $n$ over $\{0,\ldots,N-1\}$ and let $w$ be a level word of length $n$. Then for all $x,y\in I$
\begin{equation}\label{iter}
 F(l_ux,v_wy)=\sum_{m=0}^{n-1}\widehat d_{w_{\le m}}\bigl(v_{w_{>m}}y\bigr)\,\Phi_z\bigl(l_{u_{>m}}x,\,v_{w_{>m}}y\bigr)+\widehat d_w(y)\,F(x,y).
\end{equation}
Each term of the sum is an affine function of $x$. Consequently there are continuous functions $A_{u,w}$ and $B_{u,w}$ on $I$ such that
\begin{equation}\label{sect}
 F(l_ux,v_wy)=A_{u,w}(y)+B_{u,w}(y)\,x+\widehat d_w(y)\,F(x,y)\qquad(x,y\in I).
\end{equation}
\end{lemma}
\begin{proof}
For $n=1$, $u=i$ and $w=j$, formula \eqref{iter} is \eqref{fixed} at the point $(l_ix,v_jy)$, since $\widehat d_j(y)=s(v_jy)$. Let $n\ge2$ and write $u=i_1u'$ and $w=j_1w'$. The case $n=1$ at the point $(l_{u'}x,v_{w'}y)$ gives
\[
 F(l_ux,v_wy)=\Phi_z(l_ux,v_wy)+s(v_wy)\,F(l_{u'}x,v_{w'}y).
\]
We apply \eqref{iter} for the words $u'$ and $w'$ to the last factor. By \eqref{dw} we have $s(v_wy)\,\widehat d_{w'_{\le m}}(v_{w'_{>m}}y)=\widehat d_{w_{\le m+1}}(v_{w_{>m+1}}y)$ and $s(v_wy)\,\widehat d_{w'}(y)=\widehat d_w(y)$, and moreover $u'_{>m}=u_{>m+1}$ and $w'_{>m}=w_{>m+1}$. This gives \eqref{iter} for $u$ and $w$.

For $m<n$ the word $u_{>m}$ is not empty, so $l_{u_{>m}}$ maps $I$ affinely into one of the intervals $[x_i,x_{i+1}]$. For a fixed second argument the function $\Phi_z$ is affine in the first argument on such an interval. Hence each term of the sum in \eqref{iter} is affine in $x$. Its coefficients are continuous in $y$, because $\Phi_z$ and the vertical contractions are continuous.
\end{proof}

\subsection{The upper bound}\label{sec:upper}

\begin{prop}[Upper bound]\label{boxes}
For each grid, data set and scaling function $s$ there is a constant $C$ such that for all $n\ge1$
\begin{equation}\label{boxbound}
 \cN_{N^{-n}}(\Gr F)\ \le\ C\,N^{2n}\sum_{m=0}^{n}\Bigl(\frac{\Lambda}{N}\Bigr)^{m}.
\end{equation}
\end{prop}
\begin{proof}
Apply the \hyperlink{increment}{increment estimate} after Lemma~\ref{cubes} to~\eqref{fixed} in the maximum metric, with $U_{ij}=(l_i,v_j)$, $\phi_{ij}=\Phi_z\circ U_{ij}$ and $s_{ij}(x,y)=s(v_j(y))$.
For a column word $u$ and a level word $w$, $D_{(u,w)}=l_u(I)\times v_w(I)$ is a grid square and $\delta_{(u,w)}=d_w^+$. These squares cover $I^2$. Counting the $N^m$ columns for each level word of length $m$, Lemma~\ref{weights}\,(ii) gives the weight bound. Thus~\eqref{cubes:bound} gives~\eqref{boxbound}.
\end{proof}

Projecting onto $I^2$ and applying Lemma~\ref{cubes} gives
\begin{equation}\label{subcritical}
 \HH\Gr F=\BB\Gr F=2\qquad\text{for every data set, if }\Lambda\le N ,
\end{equation}
and
\begin{equation}\label{supercritical}
 \upB\Gr F\le1+\log_N\Lambda\qquad\text{for every data set, if }\Lambda>N .
\end{equation}

\subsection{Two columns with different slopes}\label{sec:slopes}
We now look for two columns with different slopes, as in the slope calculation of Section~\ref{sec:model}. For $0\le i<N$ and $y\in I$ the function $x\mapsto\Phi_z(l_ix,y)$ is affine on $I$. We denote its slope by
\begin{equation}\label{one}
 b_i(y)=\Phi_z(l_i(1),y)-\Phi_z(l_i(0),y)=\epsilon_i\bigl(\Phi_z(x_{i+1},y)-\Phi_z(x_i,y)\bigr).
\end{equation}
The function $b_i$ is continuous, and it is affine on each interval $[x_j,x_{j+1}]$. In~\eqref{iter} take $n=2$, $u=i_1i_2$ and use $y'\in I$ as the input level. Write $y=v_w y'$, so $Ty=v_{w_{>1}}y'$. The first two terms sum to the affine function $x\mapsto\Phi_z(l_{i_1}l_{i_2}x,y)+s(y)\,\Phi_z(l_{i_2}x,Ty)$ of $x$. Since $l_{i_2}$ has the derivative $\epsilon_{i_2}/N$, its slope is
\begin{equation}\label{two}
 b_{i_1i_2}(y)=\frac{\epsilon_{i_2}}{N}\,b_{i_1}(y)+s(y)\,b_{i_2}(Ty).
\end{equation}
The word $i_1i_2$ is increasing exactly when $\epsilon_{i_1}=\epsilon_{i_2}$, that is, when $i_1$ and $i_2$ have the same parity.

If all increasing two-letter words have the same slope function, every normalized row must be constant. The rows may have different values. One letter does not suffice. In Section~\ref{sec:model}, $N=2$ and only the branch $0$ is increasing, although the central row is nonconstant.

\begin{lemma}[Two-step rigidity]\label{rigidity}
If $b_{i_1i_2}(y)=b_{00}(y)$ for every increasing word $i_1i_2$ and every $y\in I$, then $\Phi_z$ does not depend on $x$. Consequently, if \eqref{mix} holds, there are an increasing word $i_1i_2$, a level word $\fw c$ with $I_{\fw c}\subset(0,1)$ and a number $\Gamma_0>0$ such that
\begin{equation}\label{gap0}
 |b_{i_1i_2}(y)-b_{00}(y)|\ge\Gamma_0\qquad\text{for all }y\in I_{\fw c}.
\end{equation}
\end{lemma}
\begin{proof}
By hypothesis all increasing two-letter words have the same slope, so in particular $b_{i\,1}=b_{00}=b_{11}$ for odd $i$. Comparing $i0$ with $00$ for even $i$ and $i1$ with $11$ for odd $i$, we obtain from \eqref{two} that $b_i=b_+:=b_0$ for even $i$ and $b_i=b_-:=b_1$ for odd $i$. Set $D=N(b_+-b_-)/2$. Comparing $00$ with $11$ gives
\begin{equation}\label{pm}
 b_+(y)+b_-(y)=-2s(y)D(Ty).
\end{equation}
Thus
\begin{equation}\label{bD}
 b_i(y)=\epsilon_i D(y)/N-s(y)D(Ty).
\end{equation}
At $y=0,1$ the corner values vanish. Summing the increments \eqref{one} and using \eqref{bD} gives
\[
 0=\sum_i\epsilon_i b_i(y)=D(y)-\epsilon_*s(y)D(Ty),
 \quad y\in\{0,1\},\qquad \epsilon_*=\sum_i\epsilon_i\in\{0,1\}.
\]
Since $T$ maps $\{0,1\}$ into itself, $M=\max\{|D(0)|,|D(1)|\}$ satisfies $M\le\smax M$. Thus $M=0$ because $\smax<1$.

At every node $x_j$ we have $Tx_j\in\{0,1\}$, so \eqref{pm} gives $b_++b_-=0$ there. The sum is affine between consecutive nodes, so it vanishes on $I$. Now \eqref{pm}, $s\ne0$ throughout $I$ and surjectivity of $T$ give $D=0$ on $I$. By \eqref{bD} all $b_i$ vanish, hence $\Phi_z$ is constant along each horizontal section.

Under \eqref{mix} some difference $b_{i_1i_2}-b_{00}$ for an increasing word is therefore nonzero somewhere. By continuity its absolute value is at least $\Gamma_0>0$ on a nondegenerate closed subinterval of $(0,1)$. This contains a level interval $I_{\fw c}$ since the mesh tends to zero, giving \eqref{gap0}.
\end{proof}

\subsection{Blocks and the proof of Theorem~\ref{main}}\label{sec:finish}
We impose two restrictions on the rows. The first keeps the slope gap away from zero at a fixed block length. The second ensures that vertical contraction is weaker than horizontal contraction. We estimate the cost of both restrictions in the sum of weights.

Fix a pair $i_1i_2$, a level word $\fw c$ and a gap $\Gamma_0$ as in Lemma~\ref{rigidity} whenever~\eqref{mix} holds. To prove the supercritical lower bound we take $\Lambda>N$ and choose $\rho$ with
\[
 1<\rho<\Lambda/N .
\]
The rows and the columns of the construction are words of length $k$, where $k>|\fw c|$ will tend to infinity. The rows are the level words
\begin{equation}\label{keep}
 \mathcal V_k=\bigl\{w=\fw cu:\ |w|=k,\ d_w^-\ge(\rho/N)^k\bigr\},\qquad\text{and we put}\qquad\Sigma_k=\sum_{w\in\mathcal V_k}d_w^- .
\end{equation}
Here rows index level words and columns index horizontal words, as distinct from rows and columns of the data table. The prefix $\fw c$ keeps the coded levels in $I_{\fw c}$, where the gap \eqref{gap0} holds. The lower bound on $d_w^-$ gives condition (ii) of Section~\ref{sec:setting}. The columns are all increasing words of length $k$, and $M_k$ denotes their number.

\begin{lemma}[The blocks]\label{blocks}\leavevmode
\begin{enumerate}
\item[\textup{(i)}] There is $c_0>0$ such that $c_0(\Lambda/N)^k\le\Sigma_k\le\Cd(\Lambda/N)^k$ for all sufficiently large $k$.
\item[\textup{(ii)}] For every increasing word $u$ of length $k$ there is an integer $0\le c_u<N^k$ with $l_u(x)=(c_u+x)/N^k$. Distinct increasing words have distinct digits $c_u$, and $M_k\ge N^{k-1}$.
\end{enumerate}
\end{lemma}
\begin{proof}
(i) By \eqref{dw}, $d_{\fw cu}^-\ge\smin^{|\fw c|}d_u^-$. Thus \eqref{levelsums} bounds the sum before the cutoff above and below by constant multiples of $(\Lambda/N)^k$. Apply the \hyperlink{discard}{discarded weight estimate} of Section~\ref{sec:scheme} with $M=N$ and $R=\Lambda/N$.

(ii) The intervals $l_u(I)$ for $|u|=k$ form the grid of order $N^k$. For increasing $l_u$ we have $l_u(x)=(c_u+x)N^{-k}$ with $c_u\in\mathbb Z$. Of the extensions of any length-$(k-1)$ prefix by $0$ and $1$, exactly one is increasing. Hence $M_k\ge N^{k-1}$.
\end{proof}
\paragraph{The recursion used in Theorems~\ref{thm:B} and~\ref{thm:D}.}\hypertarget{common-rec}{}
Take any nonempty family of level words of length $k\ge2$, with $k$ even if $s<0$, and all increasing columns of length $k$. For a two-sided sequence $e$ of these rows define $y(e)$ by the limit in Proposition~\ref{weighted}\,\textup{(b)} with $\psi_w=v_w$. This limit satisfies $y(e)=v_{e_0}(y(\sigma e))$. Put $F_e(x)=F(x,y(e))$ and $d(e)=d_{e_0}(y(\sigma e))$. Since $\widehat d_{e_0}=d_{e_0}$, equation~\eqref{sect} gives
\begin{equation}\label{block}
 F_e(l_ux)=A_u(e)+B_u(e)\,x+d(e)\,F_{\sigma e}(x),
\end{equation}
where $A_u(e)=A_{u,e_0}(y(\sigma e))$ and $B_u(e)=B_{u,e_0}(y(\sigma e))$. The coefficients and $F_e(x)$ depend continuously on the environment. Every column has the same vertical factor.

Under~\eqref{mix}, take $u_1=i_1i_20^{k-2}$ and $u_2=0^k$. Both columns are increasing. Their common suffix cancels the terms $m\ge2$ in~\eqref{iter}. The first two terms have the slopes in~\eqref{two} at $y(e)$, multiplied by the derivative $N^{-(k-2)}$ of the suffix. Thus whenever $y(e)\in I_{\fw c}$,
\[
 |B_{u_1}(e)-B_{u_2}(e)|=N^{-(k-2)}\,\bigl|b_{i_1i_2}(y(e))-b_{00}(y(e))\bigr|\ge N^{-(k-2)}\,\Gamma_0 .
\]

\begin{proof}[Proof of Theorem~\ref{main}\textup{(ii)--(iv)}]
If $z=0$, uniqueness gives $f=P_Z$. Equation~\eqref{subcritical} settles $\Lambda\le N$. For $\Lambda>N$ under~\eqref{mix}, the upper bound~\eqref{supercritical} leaves only
\begin{equation}\label{lower:sq}
 \HH\Gr F\ge1+\log_N\Lambda\qquad\text{if }\Lambda>N\text{ and \eqref{mix} holds}.
\end{equation}
Apply Proposition~\ref{weighted} to the recursion~\eqref{block} with $q=N^k$ and rows $\mathcal V_k$ for large $k$, taking $k$ even if $s<0$. Lemma~\ref{blocks}\,(i) gives $\Sigma_k>0$, so $\mathcal V_k\ne\varnothing$. Since every row starts with $\fw c$, its level map takes $Y=I_{\fw c}\subset(0,1)$ into $Y$ and into the interior of its own grid interval. These images are pairwise disjoint. The coded levels lie in $Y$, so the slope gap holds in every environment. Condition \textup{(c)} with $G=\Gr F$ follows from $F_e(x)=F(x,y(e))$. Finally,

\[
 \frac1q=N^{-k}<\Bigl(\frac{\rho}{N}\Bigr)^{k}\le d_{e_0}^-\le d(e)\le\smax^{\,k}<1 ,
\]

which verifies (ii) of Section~\ref{sec:setting}. With $a_{wu}=d_w^-$, Lemma~\ref{blocks} gives $S=M_k\Sigma_k\ge(c_0/N)\Lambda^k$. As $|\cR|\le N^k$, the \hyperlink{block-est}{block bound} in Section~\ref{sec:scheme} gives~\eqref{lower:sq}. This proves (ii) and (iv).

For constant $s$, we have $\Lambda=N^2|s|$. If $z\ne0$ and~\eqref{mix} fails, the transposed table satisfies~\eqref{mix}. Otherwise $z$ would be constant along rows and columns, hence zero by the corner values. As $s$ is constant, exchanging $x$ and $y$ in~\eqref{fixed} gives the normalized equation for the transposed table. This isometry preserves both dimensions, so (iii) follows from (ii).
\end{proof}

\subsection{Examples and remarks}\label{sec:examples}
In the examples the growth rate $\Lambda$ is computed or estimated by Lemma~\ref{weights}\,(iii). In all three the data set has the value $1$ at one interior node and $0$ at the other nodes, so that $P_Z=0$ and \eqref{mix} holds.

\begin{example}[Even grids]\label{ex:even}
Let $N$ be even and $s(y)=a+by$ with $0<a<1$ and $0<a+b<1$. The branches $v_{2i}$ and $v_{2i+1}$ satisfy $v_{2i}(y)+v_{2i+1}(y)=(4i+2)/N$ for all $y$, so $\sum_{j=0}^{N-1}v_j(y)=N/2$. Hence $\cT\one=N^2(a+b/2)\,\one$ and
\[
 \Lambda=N^2\bigl(a+b/2\bigr).
\]
For $N=2$, $a=1/2$, $b=1/4$ and the value $1$ at the centre of the square we get $\Lambda=5/2$ and $\HH\Gr f=\BB\Gr f=1+\log_2(5/2)=2+\log_2(5/4)$.
\end{example}

\begin{example}[A vertical scaling function with two corners]\label{sq:nonlinear}
Let $N=2$, with the value $1$ at the centre of the square, and
\[
 s(y)=\tfrac35+\tfrac15\bigl(|y-\tfrac14|-|y-\tfrac34|\bigr).
\]
This function takes values in $[1/2,7/10]$, and its slope changes at $1/4$ and $3/4$. Since $s(y)+s(1-y)=6/5$ and $v_1(y)=1-v_0(y)$, we get $\cT\one=(12/5)\,\one$. Thus $\Lambda=12/5$ and $\HH\Gr f=\BB\Gr f=1+\log_2(12/5)=2+\log_2(6/5)$.
\end{example}

\begin{example}[A $3\times3$ grid]\label{ex:odd}
On a grid of odd order the function $\cT\one$ is in general not constant. Let $N=3$, $s(y)=(1+y)/3$, $Z_{11}=1$, and let the other fifteen values be zero. Here $(\cT\one)(y)=(13+y)/3$, so Lemma~\ref{weights}\,(iii) gives $13/3\le\Lambda\le14/3$. In particular the system is supercritical, and $\HH\Gr f=\BB\Gr f=1+\log_3\Lambda$.

For a positive continuous $p$ on $I$, the minimum and maximum of $\cT p/p$ bound $\Lambda$ from below and above. Indeed, $l\,p\le\cT p\le u\,p$ implies $l^np\le\cT^np\le u^np$ for $0\le l\le u$, and $\cT^n\one$ lies between $\cT^np/\max_Ip$ and $\cT^np/\min_Ip$. Write $p=\cT^{18}\one$ and $\cT p$ in the Bernstein basis $\binom{19}{j}y^j(1-y)^{19-j}$, $0\le j\le19$, with coefficients $p_j$ and $\widetilde p_j$, respectively. Since $p_j>0$, the ratio $\cT p/p$ is a convex combination of the $\widetilde p_j/p_j$. Hence $\min_j \widetilde p_j/p_j\le\Lambda\le\max_j \widetilde p_j/p_j$. For this square grid one may use $\cT/3$ in the computation and multiply the resulting ratios by $3$, since each level branch occurs in three columns. Comparing all twenty ratios with the endpoints in rational arithmetic gives
\begin{gather*}
 4.5208122881925903<\Lambda<4.5208122881925930,\\
 \HH\Gr f=\BB\Gr f\approx2.373270354826 .
\end{gather*}
\end{example}

\begin{remark}[Comparison with the matrices of Jiang]\label{sec:jiang}
Assume $s>0$. In the notation of Jiang~\cite{jiang} our surface has $S(x,y)=s(y)$, $h=\Phi_Z$ and $g=P_Z$, and his additive term $\Phi_Z(x,y)-s(y)P_Z(Tx,Ty)$ is Lipschitz on the square. Let $M_n^+$ and $M_n^-$ be his upper and lower matrices of level $n$~\cite[\S3.2]{jiang}. Their indices are words of length $n$ in the cells of the grid. The entry in the row $a_1\cdots a_n$ and the column $a_2\cdots a_nb$ is the supremum, respectively the infimum, of $s$ on the projection to the second coordinate of the cell of generation $n+1$ with the word $a_1\cdots a_nb$. All other entries vanish.

We claim that the number $\rho_S$ of~\cite{jiang} equals $\Lambda$. Fix a column and a point of its cell with the second coordinate $y$. A path which contributes to this column of $(M_n^\pm)^k$ prepends $k$ cells. At each step the value of $s$ on the inverse orbit of $y$ and the extremum used in the matrix differ by a factor of at most $e^{\delta_n}$, where $\delta_n=N^{-(n+1)}\Lip(\log s)$, because the extremum is taken over an interval of length $N^{-(n+1)}$. The $k$ prepended cells consist of a level word $w$ of length $k$ and of $N^k$ horizontal choices, all with the product $d_w(y)$. By \eqref{Tk} and \eqref{transfer:sq} the sum of these products over all choices is $(\cT^k\one)(y)$. Hence the sum of the column of $(M_n^\pm)^k$ lies between $e^{-k\delta_n}(\cT^k\one)(y)$ and $e^{k\delta_n}(\cT^k\one)(y)$. By Lemma~\ref{weights}, $(\cT^k\one)(y)^{1/k}\to\Lambda$ uniformly in $y$. The largest column sum is the norm of the matrix as an operator on $\ell^1$, so the spectral radius of $M_n^\pm$ lies between $\Lambda e^{-\delta_n}$ and $\Lambda e^{\delta_n}$. Letting $n\to\infty$ gives $\rho_S=\Lambda$.

The oscillation hypothesis of~\cite[Theorem~4.4]{jiang} also follows from our result. Write $O_p(f)$ for the sum of oscillations over the generation-$p$ squares. Under~\eqref{mix} and $\Lambda>N$, Theorem~\ref{main} gives $\BB\Gr f>2$. Covering each square separately gives $\cN_{N^{-p}}(\Gr f)\le C(N^{2p}+N^pO_p(f))$, whence $N^{-p}O_p(f)\to\infty$.
\end{remark}

\subsection{The box dimension and proof of Theorem~\ref{thm:C}}\label{sec:sq-completion}
We prove the dichotomy in part (a) for both signs of $s$. For part (b) we first consider constant sums over inverse branches, then affine scaling.

\begin{prop}[Box-dimension dichotomy]\label{sq:box-dichotomy}
For the interpolant in Theorem~\ref{main} with arbitrary data, both dimensions are two when $\Lambda\le N$. When $\Lambda>N$,
\[
 \BB\Gr f=\begin{cases}
 2,&\text{if }f\text{ is Lipschitz on }I^2,\\
 1+\log_N\Lambda,&\text{otherwise.}
 \end{cases}
\]
In the Lipschitz case the Hausdorff dimension is also two.
\end{prop}
\begin{proof}
In the supercritical case we use the same pair of points at every generation. A sufficiently large difference quotient offsets the total error in the increment estimate.

The subcritical and critical cases are Theorem~\ref{main}\,(iv). Subtracting $P_Z$ preserves Lipschitz continuity and both graph dimensions, so we use the normalized function $F$ of \eqref{fixed}.
Suppose $\Lambda>N$. In this proof $w$ ranges over \emph{cell} words, so all horizontal choices are counted. Use the \hyperlink{increment}{increment estimate} after Lemma~\ref{cubes} as in Proposition~\ref{boxes}, with $D_w=U_w(I^2)$ and $d_w^-=\inf_{I^2}|\widehat d_w|$. Put $A_0=0$ and $A_n=\sum_{|w|=n}E_w$. Each word has $N^2$ extensions, so Lemma~\ref{weights}\,(ii) gives
\[
 A_{n+1}\le N A_n+N^2L\Cd\Lambda^n,\qquad
 A_n\le NL\Cd N^n\sum_{m=0}^{n-1}(\Lambda/N)^m\le K\Lambda^n .
\]
The reverse triangle inequality and the lower weight bound now give, for all $p,p'\in I^2$ and $k\ge1$,
\[
 \sum_{|w|=k}\osc_{D_w}F
 \ge \sum_{|w|=k}d_w^-|F(p)-F(p')|-A_k d(p,p')
 \ge \Lambda^k\big(\Cd^{-1}|F(p)-F(p')|-K d(p,p')\big).
\]
If $F$ is not Lipschitz, choose $p,p'$ for which the expression in parentheses is strictly positive, say $c$. The same pair works at every generation $k$.

The function $F$ is continuous, and each $D_w$ is a closed square of side $N^{-k}$ in the grid. The range of $F$ over $D_w$ contains an interval of length $\osc_{D_w}F$. Thus the number of grid cubes of side $N^{-k}$ meeting its graph over $D_w$ is at least $N^k\osc_{D_w}F$. A cube is counted for at most four closed base squares. Therefore
\[
 \cN_{N^{-k}}(\Gr F)\ge\tfrac14 N^k\sum_{|w|=k}\osc_{D_w}F\ge\tfrac c4 (N\Lambda)^k.
\]
Together with Proposition~\ref{boxes}, this gives the second branch of the dichotomy. If $F$ is Lipschitz, the map $p\mapsto(p,F(p))$ is bi-Lipschitz from $I^2$ onto its graph and both dimensions equal two.
\end{proof}

\paragraph{Bounded variation in the product case.}\hypertarget{bv-profile}{}
Suppose $\Lambda>N$ and every normalized row is constant, so that $f(x,y)=P_Z(x,y)+g(y)$. Then
\[
             g\in BV(I)\quad\Longleftrightarrow\quad g\text{ is Lipschitz on }I .
\]
Indeed, if $g$ has total variation $V<\infty$, divide $I$ into $M$ equal closed intervals $J$ with disjoint interiors. The sum of the variations $V_J$ on these intervals is at most $V$. On each square in the row over $J$ the oscillation of $f$ is at most $V_J+\Lip(P_Z)/M$. Counting the $M$ squares per row as in Lemma~\ref{cubes} gives $\cN_{1/M}(G)\le (8+4V+4\Lip(P_Z))M^2$. Thus $\BB G=2$ by projection and Proposition~\ref{sq:box-dichotomy} forces $f$ to be Lipschitz. Restriction to $x=0$ and subtraction of $P_Z(0,\cdot)$ give the claim. The converse follows by summing the Lipschitz bound over a partition.

For a related box dimension criterion in terms of total variation and spectral radii, see Jiang and Ruan~\cite[Theorem~2.2]{jr}. Their one-dimensional construction uses increasing branches, whereas our level maps alternate in orientation.

\begin{corollary}[Constant sum over inverse branches]\label{cor:constant-sum}
Let $N\ge2$ and let $s$ be as in Theorem~\ref{main}. Suppose that
\[
 \sum_{j=0}^{N-1}|s(v_j(t))|=C>1\qquad(t\in I).
\]
If $z_{ij}\ne0$ for at least one pair $0\le i,j\le N$, then $f$ is not Lipschitz and
\[
 \Lambda=NC,\qquad \BB\Gr f=2+\log_N C.
\]
\end{corollary}
\begin{proof}
The constant function $\one$ is an eigenfunction of $\cT$ with eigenvalue $NC$, which also equals the operator norm by positivity. Thus $\Lambda=NC$, so $C>1$ is equivalent to $\Lambda>N$.
If $z_{ij}\ne z_{0j}$ for some $i,j$, Theorem~\ref{thm:B}\,(a) gives both dimensions as $1+\log_N(NC)=2+\log_N C>2$. In particular $f$ cannot be Lipschitz. It remains to consider the case $z_{ij}=z_{0j}$ for all $i,j$.
In this case $F(x,y)=g(y)$ by uniqueness, where $g\ne0$ and
\[
 g(y)=\varphi(y)+s(y)g(Ty),\qquad g(0)=g(1)=0 .
\]
Here $\varphi$ interpolates $z_{0j}$ linearly between consecutive nodes. Put $Uh=\sum_j h\circ v_j$ and $a=\operatorname{sgn}(s)C$. Evaluate the equation for $g$ at $v_j(t)$ and sum over $j$. Since $T(v_j(t))=t$ and $s$ has constant sign, the coefficient of $g(t)$ is $\sum_j s(v_j(t))=a$. Both $\sum_j\varphi\circ v_j$ and $\sum_j v_j$ are affine. Thus for constants $A,B,d,\xi$ we have
\[
 Ug=ag+A+B\,\mathrm{id},\qquad U\mathrm{id}=d+\xi\,\mathrm{id}.
\]
Each of the $N$ branches contracts by $1/N$, so $\Lip(Uh)\le\Lip(h)$ and $|\xi|\le1$. For $h=(a-\xi)g+B\,\mathrm{id}$ we have $Uh=ah+(a-\xi)A+Bd$. If $g$ were Lipschitz, then $|a|\Lip(h)\le\Lip(h)$. Since $|a|>1$, $h$ would be constant. Its endpoint values are $0$ and $B$, whence $B=0$ and $g=0$ as $a\ne \xi$, a contradiction. Adding $P_Z$ preserves the failure of Lipschitz continuity. Proposition~\ref{sq:box-dichotomy} gives the formula.
\end{proof}

\noindent\emph{Example for Corollary~\ref{cor:constant-sum}.}
Let $N=3$, $s(t)=1/2+\cos(\pi t)/4$ and
$(Z_{i0},Z_{i1},Z_{i2},Z_{i3})=(0,1,0,0)$ for each $i$. Here $P_Z=0$ and $1/4\le s\le3/4$. With $u=\pi t/3$ the three cosine terms sum to
\[
 \cos u+\cos(2\pi/3-u)+\cos(2\pi/3+u)
 =(1+2\cos(2\pi/3))\cos u=0 .
\]
Hence $C=3/2$, $\Lambda=9/2$ and $\BB\Gr f=2+\log_3(3/2)\approx2.36907$. Corollary~\ref{cor:constant-sum} does not determine the Hausdorff dimension in this example.

\begin{prop}[Affine scaling functions on grids of arbitrary order]\label{sq:affine-all}
Let $s$ be as in Theorem~\ref{main} and affine. Write $r(y)=|s(y)|=a+by$. If the normalized data are not all zero, then
\[
 \BB\Gr f=\max\{2,1+\log_N\Lambda\}.
\]
For even $N$ we have $\Lambda=N^2(a+b/2)$. For odd $N$ we have
\[
 N^2(a+b/2)-|b|/2\le\Lambda\le N^2(a+b/2)+|b|/2.
\]
\end{prop}
\begin{proof}
For even $N$, Example~\ref{ex:even} applied to $r$ gives the constant sum $N(a+b/2)$. Theorem~\ref{main}\,(iv) and Corollary~\ref{cor:constant-sum} give the result. For odd $N$ the branches in~\eqref{branches} satisfy $\sum_j v_j(t)=N/2+(t-1/2)/N$. Hence $(\cT\one)(t)=N^2(a+b/2)+b(t-1/2)$, proving the bounds by Lemma~\ref{weights}\,(iii).

It remains to consider odd $N$, $\Lambda>N$ and constant normalized rows. As in the proof of Corollary~\ref{cor:constant-sum}, $F(x,y)=g(y)$ with $g\ne0$. For the reflection $R(t)=1-t$, replace $(g,\varphi,s)$ by $(g\circ R,\varphi\circ R,s\circ R)$ if necessary to write $r(t)=A-Bt$, $B\ge0$. For odd $N$, $RT=TR$ and $Rv_jR=v_{N-1-j}$. Thus the reflected profile satisfies the same type of equation, and conjugation by $h\mapsto h\circ R$ preserves $\Lambda$. Since $N^2-2N-1\ge0$,
\[
 N<\Lambda\le N^2(A-B/2)+B/2\le N^2(A-B/N)=N^2r(1/N).
\]
Write $\varphi(t/N)=ct/N$ and $D_j(t)=\prod_{m=1}^js(t/N^m)$. Iterating the equation for $g$ on the first branch gives
\[
   \frac{g(t/N^k)}{D_k(t)}      =g(t)+ct\sum_{j=1}^k\frac{N^{-j}}{D_j(t)} .
\]
The ratio of successive absolute values in the sum is at most $1/(Nr(1/N))<1$. If $g$ were Lipschitz, the absolute value of the left side would be bounded by $\Lip(g)t[Nr(1/N)]^{-k}$ and tend to zero. At $t=1$ the limiting sum is nonzero. Its terms are positive for $s>0$ and alternate with strictly decreasing magnitudes for $s<0$. Thus $g(1)=0$ forces $c=0$. Passing to the limit for every $t$ gives $g=0$, a contradiction. Proposition~\ref{sq:box-dichotomy} completes the proof.
\end{proof}
This proves Theorem~\ref{thm:C}. Part (a) is independent of Theorem~\ref{rg}. In part (b), when~\eqref{mix} holds, we used Theorem~\ref{thm:B}(a) and hence Theorem~\ref{rg}.

\noindent\emph{An endpoint criterion for Theorem~\ref{thm:C}.} Assume $\Lambda>N$ and $z\ne0$. For any $N\ge2$, if the Lipschitz scaling function $s$ is positive and $s(0)>1/N$, then $f$ is not Lipschitz and $\BB\Gr f=1+\log_N\Lambda$. For odd $N$, $s(1)>1/N$ also suffices by reflection, since $RT=TR$. Only constant normalized rows remain to be considered. In the first case choose $1/N<\beta<s(0)$. By continuity, $s(t/N^j)\ge \beta$ for all $t\in I$ and all sufficiently large $j$. Thus the positive terms $N^{-j}/D_j(t)$ eventually decrease at least geometrically, with ratio at most $1/(N\beta)<1$. This gives both convergence and $g(t/N^k)/D_k(t)\to0$ under the Lipschitz assumption, so the same contradiction follows.

\begin{example}[A Lipschitz interpolant with $\Lambda>N$]\label{sq:counterexample}
On the grid of order $2$, take $Z_{i0}=Z_{i2}=0$ and $Z_{i1}=1$ for every $0\le i\le2$. The normalized data are the original data. There exists a positive Lipschitz scaling function $s<1$ for which
\[
 \Lambda\ge2\sqrt{50/49}>2,\qquad \HH\Gr f=\BB\Gr f=2.
\]
In particular, nonzero normalized data and the condition $\Lambda>N$ do not suffice for the dimension formula of Theorem~\ref{thm:B}.
\end{example}
\begin{proof}
Let $T(t)=1-|2t-1|$ be the tent map on $I$. Put $a=3/4$ and
\[
 g_n(t)=\sum_{j=0}^na^jT^{j+1}(t),\qquad
 \kappa(t)=a\frac{g_{15}(t)}{g_{16}(t)}\quad(0<t<1),\qquad s(y)=\kappa(Ty).
\]
Here $T^j$ denotes the $j$-fold iterate. The functions $g_n$ are nonnegative, piecewise affine and satisfy $g_n(0)=g_n(1)=0$, $g_n(1/2)=1$ and $g_n\ge T>0$ in $(0,1)$. Near each endpoint, both $g_{15}$ and $g_{16}$ are positive multiples of the distance from that endpoint, with slope magnitudes $\sum_{j=0}^{15}a^j2^{j+1}$ and $\sum_{j=0}^{16}a^j2^{j+1}$ respectively. Thus their quotient is constant in a neighborhood of each endpoint and extends there by continuity. On a closed interior interval the denominator has positive minimum, so $\kappa$ is Lipschitz on $I$. Also $0<\kappa\le a<1$, since $g_{16}\ge g_{15}>0$ in the interior, and the same bounds hold for the endpoint values. Hence $s$ is a permitted vertical scaling function.

The identity $g_{16}(y)=T(y)+a g_{15}(Ty)$ gives
\[
 g_{16}(y)=T(y)+s(y)g_{16}(Ty),
\]
including at the endpoints and at $y=1/2$. Since $P_Z=0$ and $\Phi_Z(x,y)=T(y)$, uniqueness in Theorem~\ref{main} gives $f(x,y)=g_{16}(y)$. It is Lipschitz, so both dimensions of its graph equal two.

It remains to bound the growth rate $\Lambda$. Write $v_0(t)=t/2$ and $v_1(t)=1-t/2$. Because $T\circ v_j$ is the identity, the one-dimensional operator $\cL=\cT/2$ satisfies
\[
 (\cL h)(t)=\kappa(t)\bigl(h(v_0(t))+h(v_1(t))\bigr).
\]
For $t\in J'=[1/4,7/8]$ we have $T(t)\ge1/4$, and
\[
 g_{15}(t)\ge1/4,\qquad 0\le g_{16}(t)-g_{15}(t)=a^{16}T^{17}(t)\le a^{16}<1/80.
\]
These rational bounds imply $\kappa(t)\ge(3/4)(1/4)/(1/4+1/80)=5/7$. For $J=[1/4,3/4]$ we have $v_1(J)\subset J'$ and $v_0v_1(J),v_1v_1(J)\subset J$. Since $\cL$ is positive, keeping only the two terms passing first through $v_1$ gives, for every nonnegative $h$ with $h\ge c$ on $J$,
\[
 (\cL^2h)(t)\ge2(5/7)^2c=(50/49)c\qquad(t\in J).
\]
Induction yields $(\cL^{2k}\one)(t)\ge(50/49)^k$ on $J$. Taking roots in \eqref{Lambda} and using $\cT=2\cL$ proves $\Lambda\ge2\sqrt{50/49}>2$.
\end{proof}

The example has data constant along the first coordinate, so it does not contradict Theorem~\ref{main}\,(ii). Neither criterion in Theorem~\ref{thm:C}\,(b) applies, since $s(0)=s(1)<s(1/4)=3/4$ and $|s(v_0(t))|+|s(v_1(t))|=2\kappa(t)$ is nonconstant. It shows that the formula $1+\log_N\Lambda$ cannot be extended to all nonzero normalized data without an additional condition. Proposition~\ref{sq:box-dichotomy} identifies the exceptional alternative for the box dimension in the square-grid model.

\paragraph{The remaining Hausdorff question.} In the supercritical product case $\HH G=1+\HH\Gr g$ by the shear and the product formula with an interval. Does $\HH\Gr g=\log_N\Lambda$ hold for nonconstant affine $s$ and nonzero normalized data? The one-variable branches have the form
\[
 (t,z)\longmapsto
     \bigl(v_j(t),\varphi(v_j(t))+s(v_j(t))z\bigr).
\]
Whenever $s$ varies on the branch, this is a non-affine planar map. Even an affine nonconstant $s$ produces a mixed term. Theorem~\ref{rg} requires the recursion~\eqref{randomrec}, in which the multiplier of the next function is independent of the horizontal variable. In the product case the horizontal sections of $F$ are constant, so slicing along them gives only $\HH G\ge2$.

\subsection{Typical sections and the dimension of the surface over the square}\label{sec:typical}
Let $G_y=\{(x,f(x,y)):x\in I\}$ and $r=|s|$. When~\eqref{mix} holds, fix a pair $i_1i_2$ and an interval $I_{\fw c}$ as in Lemma~\ref{rigidity}.

\begin{definition}[Block laws]\label{def:blocklaw}
A \emph{block law} is a probability vector $\pi$ with positive entries on a nonempty set $\mathcal W$ of level words of a common length $\ell\ge1$. Choose independent words $w_1,w_2,\ldots$ with law $\pi$. Let $\eta$ be the distribution of the level $\lim_{m\to\infty}v_{w_1}\circ\cdots\circ v_{w_m}(0)$. Under~\eqref{mix}, we call the law \emph{admissible} for the fixed interval $I_{\fw c}$ if
\begin{equation}\label{admissible}
      \min_{w\in\mathcal W} d_w^->N^{-\ell},
             \qquad \eta(I_{\fw c})>0 .
\end{equation}
Define
\[
  \lambda(\eta,\ell)=\frac{1}{\ell}\int\sum_{j=0}^{\ell-1}\log_N r(T^jy)\,d\eta(y),
       \qquad H_N(\pi)=-\sum_{w\in\mathcal W}\pi_w\log_N\pi_w .
\]
\end{definition}

\begin{maintheorem}[Typical horizontal sections]\label{thm:D}
Let $f$ be the bilinear FIS of Theorem~\ref{main} with arbitrary data on the square of order $N\ge2$, and let $G=\Gr f$. The factor $s(y)$ is Lipschitz with $0<|s|<1$ on $I$. Use the block laws of Definition~\ref{def:blocklaw}.
\begin{enumerate}
\item[\textup{(a)}] For any block law with $\lambda(\eta,\ell)\le-1$, we have $\HH G_y=\BB G_y=1$ for $\eta$-almost every $y$. If $\lambda(\eta,\ell)<-1$, then $f(\cdot,y)$ is Lipschitz on $I$ for $\eta$-almost every $y$.
\item[\textup{(b)}] Assume~\eqref{mix}. For every admissible block law,
\begin{equation}\label{typical}
           \HH G_y=\BB G_y=2+\lambda(\eta,\ell)
                      \qquad\text{for }\eta\text{-almost every }y .
\end{equation}
The uniform law on all $N$ single letters induces Lebesgue measure. If $\min_I r>1/N$, this law is admissible.
\item[\textup{(c)}] Under~\eqref{mix}, if $\Lambda>N$, then
\begin{equation}\label{sectionopt}
 \HH G=\sup_{(\ell,\mathcal W,\pi)}\left\{2+\lambda(\eta,\ell)+\frac{H_N(\pi)}{\ell}\right\}.
\end{equation}
The supremum runs over all lengths $\ell\ge1$, supports $\mathcal W$ and probability vectors $\pi$ satisfying~\eqref{admissible}, with $\eta$ induced by $\pi$. Its value is unchanged if every word in $\mathcal W$ is required to begin with $\fw c$.

\end{enumerate}
\end{maintheorem}

\begin{proof}
For an admissible law the mean of $\log_N|s|$ determines the typical section dimension. To recover the dimension of the surface we must also count the levels carrying such sections. Step~4 measures this contribution by entropy, and Step~5 chooses laws approaching the required growth rate.

\emph{Step 1. Growth of the products and the upper bound in \textup{(a)} and \textup{(b)}.}
The polynomial shear allows us to use $F$ throughout. Write $D_n(y)=\prod_{j=0}^{n-1}r(T^jy)$ and $D_0=1$. Since $T^\ell v_w=\mathrm{id}$ for each $w\in\mathcal W$, applying $T^\ell$ to the coded level deletes its first block. Hence $\eta$ is invariant and ergodic for $T^\ell$, as a factor of the Bernoulli shift. Applying the ergodic theorem to $\log_N D_\ell$ gives
\[
         n^{-1}\log_N D_n(y)\longrightarrow\lambda(\eta,\ell)
\]
for $\eta$-almost every $y$, first on multiples of $\ell$ and then for all $n$ by boundedness of $\log r$. Write $\lambda=\lambda(\eta,\ell)$. If $0<\alpha\le1$ and $\lambda+\alpha<0$, we have
\[
 \big(D_n(y)N^{\alpha n}\big)^{1/n}\longrightarrow N^{\lambda+\alpha}<1,
 \qquad C_{\alpha,y}=\sum_{j\ge0}D_j(y)N^{\alpha j}<\infty .
\]
The series converges by the root test. Let $L$ be a uniform Lipschitz constant of $\Phi_z$ in $x$. Iterate~\eqref{fixed}, using $|T^jx-T^jx'|\le\min(1,N^j|x-x'|)\le N^{\alpha j}|x-x'|^\alpha$. As the remainder tends uniformly to zero,
\[
 |F(x,y)-F(x',y)|\le L C_{\alpha,y}|x-x'|^\alpha .
\]
Covering the graph over intervals of length $t$ takes $O_{\alpha,y}(t^{\alpha-2})$ squares of side $t$. Letting $\alpha$ increase to $\min(1,-\lambda)$ along a sequence gives $\upB G_y\le\max(1,2+\lambda)$. For $\lambda\le-1$, projection onto the $x$-axis gives equality with one without~\eqref{mix} or~\eqref{admissible}. For $\lambda<-1$ take $\alpha=1$. Adding the affine function $P_Z(\cdot,y)$ preserves Lipschitz continuity.

Under~\eqref{admissible}, $\eta$-almost every $y$ lies in some $I_w$ with $w\in\mathcal W$, so
\[
  \log_N D_\ell(y)\ge\log_N\min_{w\in\mathcal W}d_w^->-\ell .
\]
Integrating gives $\lambda>-1$.

\emph{Step 2. The block recursion and slope gap in \textup{(b)}.}
Use even multiples $k$ of $\ell$, that is, $k=2m\ell$. Group the independent words into rows of length $k$, and take their two-sided independent extension. The coded level $y(e)$ still has law $\eta$. With $q=N^k$, take as columns all $M_k$ increasing horizontal words. The \hyperlink{common-rec}{block recursion}~\eqref{block} holds with common coefficient $d(e)=D_k(y(e))$ since $k$ is even. By~\eqref{admissible},
\[
        q^{-1}<(\min_{w\in\mathcal W}d_w^-)^{k/\ell}
             \le d(e)\le\smax^k<1 .
\]
On the event $y(e)\in I_{\fw c}$ of positive probability, the common suffix calculation in Section~\ref{sec:finish} gives a slope gap of at least $N^{-(k-2)}\Gamma_0$. Since the two vertical factors coincide, the gap after applying the slope maps is independent of the incoming slope.

\emph{Step 3. From block growth rates to typical sections.}
We apply~\eqref{eq:graphinput} directly, so the level intervals may share endpoints. Since $\ell$ divides $k$, invariance under $T^\ell$ gives
\[
 \log_N D_k=\sum_{i=0}^{k/\ell-1}(\log_N D_\ell)\circ T^{i \ell},
 \qquad \int\log_N D_k\,d\eta=k\lambda(\eta,\ell).
\] The sum of the vertical factors is $M_kD_k(y(e))$. Thus the parameter $p$ in~\eqref{eq:graphinput}, with $q=N^k$, satisfies
\[
 p=\frac{\log_N M_k}{k}+\lambda(\eta,\ell)\ge1-\frac1k+\lambda(\eta,\ell)>0
\]
for large $k$, since $M_k\ge N^{k-1}$ and $\lambda(\eta,\ell)>-1$. The graph on the retained columns thus has dimension $1+p$ almost surely. By inclusion and the inverse shear, $\HH G_{y(e)}\ge 2+\lambda(\eta,\ell)-1/k$. As in the proof of Proposition~\ref{weighted}, the images of compact sets of good environments with probabilities tending to one give a Borel set of good levels of full $\eta$-measure. Intersect these sets over all sufficiently large $k=2m\ell$ and let $m\to\infty$ to obtain~\eqref{typical}.

\emph{Lebesgue measure.} For uniform single letters the coding identity is $\eta=N^{-1}\sum_j(v_j)_*\eta$. A change of variables on the $N$ grid intervals shows that Lebesgue measure is stationary. Stationarity determines the law uniquely. Indeed, after $n$ iterations the integrals of any continuous test function under two stationary laws differ by at most its modulus of continuity at $N^{-n}$. This proves the assertion about Lebesgue measure. Under $\min_I r>1/N$, all one-letter weights exceed $N^{-1}$ and $I_{\fw c}$ has positive length, proving admissibility.

\emph{Step 4. Slicing for an arbitrary admissible law in \textup{(c)}.}
Fix an admissible law and put $h=H_N(\pi)/\ell$.
We first show that
\[
             \HH G\ge 2+\lambda(\eta,\ell)+h .
\]
For $h=0$ this follows from a single section in part \textup{(b)}.
Otherwise fix $0<\alpha<h$. By the strong law, the probability of
the first $m$ blocks of a typical code is $N^{-m\ell h+o(m)}$.
Let $A$ consist of codes for which the prefix probability is at most $N^{-m\ell\alpha}$ for every $m\ge m_0$. This set is closed since each constraint depends on finitely many coordinates. Choose $m_0$ so that $\PP(A)>0$, where $\PP$ is the coding law. Project $\PP|_A/\PP(A)$ to the level coordinate and call the resulting measure $\nu$.

Distinct prefixes of $m$ blocks give distinct grid intervals of
length $N^{-m\ell}$. A ball of radius $N^{-m\ell}$ meets at most four
such closed intervals, including possible endpoint contacts.
Indeed, their centres are spaced at least $N^{-m\ell}$ apart in an interval of length $3N^{-m\ell}$. Each prefix meeting the chosen set of codes has original probability
at most $N^{-m\ell\alpha}$. Thus for every $y$ and $N^{-(m+1)\ell}<\delta\le N^{-m\ell}$ with $m\ge m_0$ we have \[\nu(B(y,\delta))\le\frac{4N^{-m\ell\alpha}}{\PP(A)}\le\frac{4N^{\ell\alpha}}{\PP(A)}\,\delta^\alpha.\] Since $\nu\ll\eta$, part \textup{(b)} and Lemma~\ref{slicing} give the required inequality on letting $\alpha\uparrow h$.

\emph{Step 5. Approximating the variational supremum with a fixed prefix.}
Fix $1<\rho<\Lambda/N$. For each sufficiently
large $\ell$ use $\mathcal W=\mathcal V_\ell$ from~\eqref{keep} with weight $r$ and
$\pi_w=d_w^-/\Sigma_\ell$. These laws are admissible since all coded
levels lie in $I_{\fw c}$ and $d_w^-\ge(\rho/N)^\ell>N^{-\ell}$.
Since $\eta$ is the law of $v_w y$ for an independent first block $w\sim\pi$ and tail level $y\sim\eta$, the identity $D_\ell(v_w y)=d_w(y)\ge d_w^-$ gives
\[
 H_N(\pi)+\ell\lambda(\eta,\ell)
 \ge H_N(\pi)+\sum_w\pi_w\log_N d_w^-=\log_N\Sigma_\ell .
\]
By Lemma~\ref{blocks}\,(i), $\ell^{-1}\log_N\Sigma_\ell\to\log_N(\Lambda/N)$.
Thus even the restricted supremum is at least $1+\log_N\Lambda$.
The slicing argument above bounds the unrestricted supremum by $\HH G$,
and \eqref{supercritical} gives $\HH G\le 1+\log_N\Lambda$.
Both suprema therefore equal $\HH G$ for every choice of $I_{\fw c}$ in Lemma~\ref{rigidity}.
\end{proof}

For comparison, the classical slicing theorem gives $\HH G_y\le\HH G-1$ for Lebesgue-almost every $y$ (see~\cite[Theorem~1.6.2]{bp}). The optimization over level distributions in~\eqref{sectionopt} is analogous to the choice of row weights in McMullen's calculation for self-affine carpets~\cite{mc}.

\paragraph{A strict dimension gap for Lebesgue-typical levels.}
Take the central peak of height one, all other grid values zero, $N=2$ and $s(y)=\pm(3/5+y/5)$. Since $v_0(y)+v_1(y)=1$, we have $\cT\one=(14/5)\one$. Thus $\Lambda=14/5$ and $\min r=3/5>1/2$. The mean of $r$ is $7/10$. For $u(t)=r(t)/(7/10)$, the inequality $\log u\le u-1$ is strict except at $t=1/2$. Integrating gives $\int_0^1\log_2 r(t)\,dt<\log_2(7/10)$. By Theorem~\ref{thm:D}\,(b) for the uniform law and Theorem~\ref{thm:B}\,(a), for Lebesgue-almost every $y$ we obtain
\[
 \HH G_y=2+\int_0^1\log_2(3/5+t/5)\,dt
       <2+\log_2(7/10)=\HH G-1 .
\]
Thus adding one to the dimension of a Lebesgue-typical section gives a strict lower bound for $\HH G$. Taking the supremum over admissible block laws in~\eqref{sectionopt} gives equality.

\paragraph{Lipschitz sections on surfaces of dimension close to three.}
Keep the same grid data. For an integer $m\ge3$ put $a=2^{-m-1}$ and $c=2^{-1/m}$. Take $s=2^{-1/a}$ on $[0,a]$ and $s=c$ on $[2a,1]$, with linear interpolation in between. Since $s\le c$ throughout,
\[
 \int_0^1\log_2 s(t)\,dt\le a(-1/a)+(1-a)(-1/m)=-1-(1-a)/m<-1 .
\]
For the uniform single-letter law the level distribution is Lebesgue measure, whether or not the law is admissible. Thus $\lambda<-1$. By Theorem~\ref{thm:D}\,(a), $f(\cdot,y)$ is Lipschitz and $\HH G_y=\BB G_y=1$ for Lebesgue-almost every $y$.

In $\cT^m\one$ retain the $2^{m-1}$ level words ending in $1$. Every nonempty suffix starts with $j$ zeros followed by a $1$, with $j<m$. Its image lies in $[2^{-j-1},1]\subset[2a,1]$ since $v_1(I)=[1/2,1]$. Thus each retained word has weight $c^m$. Counting the two columns at each step gives $\cT^m\one\ge 2^m2^{m-1}c^m\one=2^{2m-2}\one$. By positivity, we can iterate this bound and $\cT\one\le4c\one$ to obtain $2^{2-2/m}\le\Lambda\le2^{2-1/m}$. The central peak satisfies~\eqref{mix}, so Theorem~\ref{thm:B}\textup{(a)} yields
\[
 3-\frac{2}{m}\le\HH G=\BB G=1+\log_2\Lambda\le3-\frac{1}{m}.
\]

\begin{corollary}[Exceptional levels]\label{cor:exceptional-levels}
In the setting of Theorem~\ref{thm:D}, let
\[
 E=\{y\in I:f(\cdot,y)\ \text{is not Lipschitz on }I\},\qquad
 G_E=\{(x,y,f(x,y)):x\in I,\ y\in E\}.
\]
Then $E$ is a $G_\delta$ set, $T^{-1}E=E$ and $\mathcal L^1(E)\in\{0,1\}$.
If~\eqref{mix} holds and $\Lambda>N$, then $E$ is dense and hence residual in $I$. With $s_{\max}=\max_I|s|$ we have
\[
 \HH G_E=\HH G,\qquad
 \HH E\ge \log_N\!\left(\frac{\Lambda}{N s_{\max}}\right).
\]
In the preceding family, $\mathcal L^1(E)=0$ and $\HH E\ge 1-1/m$.
\end{corollary}
\begin{proof}
For each positive integer $k$, the levels at which the section has Lipschitz constant at most $k$ form a closed set by continuity of $f$. Their union is $I\setminus E$. On each horizontal cell,~\eqref{raw} expresses $f(\cdot,y)$, after affine reparametrization, as an affine function plus $s(y)f(\cdot,Ty)$. Since $s(y)\ne0$, one cell recovers the latter section. Conversely, finitely many Lipschitz pieces that agree at their endpoints give a Lipschitz function. Thus $T^{-1}E=E$. The uniform single-letter law makes $T$ ergodic for Lebesgue measure by Step~1 of the proof of Theorem~\ref{thm:D}, giving the zero-one law.

Assume now~\eqref{mix} and $\Lambda>N$. By Theorem~\ref{thm:D}\,(c) we may restrict~\eqref{sectionopt} to admissible laws with the common prefix $\fw c$. Fix such a law and put $h=H_N(\pi)/\ell$. By~\eqref{admissible},
$-1<\lambda(\eta,\ell)\le\log_N s_{\max}<0$.
By part~\textup{(b)}, $\HH G_y=2+\lambda(\eta,\ell)>1$ for $\eta$-almost every $y$. A Lipschitz graph has dimension at most one, so $\eta(E)=1$.

Each block tail lies in $I_{\fw c}\subset(0,1)$. Thus for some fixed $\delta>0$ the ball of radius $\delta N^{-n\ell}$ about any coded level stays in its $n$-block interval. For $0<\alpha<h$, the prefix probability estimate in Step~4 gives $\eta(B(y,r))\le C_y r^\alpha$ for $\eta$-almost every $y$. Enlarge $C_y$ to cover all radii. For some integer $M$ the centres where $C_y\le M$ have positive outer measure. On their closure the bound holds with $2^\alpha M$, since each ball of radius $r>0$ there lies in a ball of radius $2r$ about one of these centres. Restrict $\eta$ to this closed set. Doubling the radius once more gives a bound with constant $4^\alpha M$ for arbitrary centres. Since $\eta(E)=1$, the mass distribution principle gives $\HH E\ge h$ on letting $\alpha\uparrow h$. The sections of $G_E$ and $G$ agree on $E$, so Lemma~\ref{slicing} gives $\HH G_E\ge 2+\lambda(\eta,\ell)+h$ by the same limit. For $h=0$ a single such section suffices.
Taking the supremum and using $G_E\subset G$ gives
\[
 1+\log_N\Lambda=\HH G=\HH G_E\le 2+\log_N s_{\max}+\HH E .
\]
This proves the bound. It is positive, so $E$ is nonempty. Every level interval of order $n$ contains an inverse image under $T^n$ of a point of $E$. Invariance and the interval lengths $N^{-n}$ give density.

For constant $s$ the bound is sharp since $\Lambda=N^2|s|$ gives $\HH E=1$. In the preceding family, almost every section is Lipschitz and the bound follows from $s_{\max}=2^{-1/m}$ and $\Lambda\ge 2^{2-2/m}$.
\end{proof}

\section{The Massopust FIS}\label{tri:model}
We use the conventions of B\'ar\'any and Verma~\cite{bv} for the triangles of Massopust~\cite{massopust}.

\subsection{Definition and statement}\label{sec:tri-def}
To study horizontal sections we need coordinates in which every map of the construction acts separately on the horizontal coordinate and on the level. We therefore use the coordinates $(x,t)$ in which the triangle is
\[
 \Delta=\{(x,t):0\le t\le1,\ t/2\le x\le1-t/2\}.
\]
The linear map $(x,t)\mapsto(x,\sqrt3\,t/2)$ sends $\Delta$ onto the equilateral triangle with the vertices $(0,0)$, $(1,0)$ and $(1/2,\sqrt3/2)$ which is used in~\cite{bv}. Thus $t$ is the height measured in units of the altitude. We call it the \emph{level}. Since the map is linear and invertible, the dimensions of graphs are the same in both systems of coordinates.

Each cell admits two affine maps from $\Delta$ preserving horizontals, differing by the reflection $x\mapsto1-x$ of the source. The choice can change the surface. Following~\cite[\S1.2]{bv}, we orient the copies using the data. This makes the horizontal slopes nonpositive by~\eqref{tri:slope}, as used in Section~\ref{tri:variable}. With a common constant factor this gives the model of~\cite{bv} with equal scaling parameters.

\begin{definition}[Subdivision, data set and maps]\label{def:tri}
Let $N\ge3$. Divide each side of $\Delta$ into $N$ equal parts and draw the lines through the division points parallel to the sides. They divide $\Delta$ into $N^2$ triangles, of which $N(N+1)/2$ point upward and $N(N-1)/2$ point downward. For $0\le j<N$ the \emph{strip} $j$ consists of the triangles which lie between the levels $j/N$ and $(j+1)/N$.
\begin{enumerate}
\item[\textup{(a)}] A \emph{data set} assigns a real value to each of the $(N+1)(N+2)/2$ vertices of the subdivision. We always assume that the values at the vertices on $\partial\Delta$ are zero.
\item[\textup{(b)}] Let $i$ be a triangle of the subdivision in the strip $j$, and let $x_L$ be the first coordinate of the left endpoint of its horizontal edge. Put $\epsilon_i=1$ if the data value at the left endpoint of the horizontal edge is at least the data value at its right endpoint, and $\epsilon_i=-1$ otherwise. The map $U_i:\Delta\to\Delta$ is
\[
 U_i(x,t)=(l_i(x),v_i(t)),\qquad l_i(x)=x_L+\frac{(1-\epsilon_i)/2+\epsilon_ix}{N},
\]
where $v_i(t)=(j+t)/N$ if the triangle $i$ points upward and $v_i(t)=(j+1-t)/N$ if it points downward.
\item[\textup{(c)}] $\phi_i$ denotes the affine function on $\Delta$ whose value at each of the three vertices of $\Delta$ is the data value at the image of this vertex under $U_i$. The coefficient of $x$ in $\phi_i$ is denoted by $b_i$.
\end{enumerate}
\end{definition}
The map $U_i$ takes $\Delta$ onto triangle $i$ and $(0,0)$ to the endpoint of its horizontal edge with the greater data value (the left endpoint in a tie). Thus
\begin{equation}\label{tri:slope}
 b_i=\phi_i(1,0)-\phi_i(0,0)\le0,
\end{equation}
and $|b_i|$ is the absolute height difference along that edge.
The function $\phi_i\circ U_i^{-1}$ is the affine function on the triangle $i$ which interpolates the data values at its three vertices.

The next lemma extends the constant-factor construction of~\cite{massopust,gh} to scaling at the image level.

\begin{lemma}[Existence]\label{tri:exist}
Let a data set as in Definition~\textup{\ref{def:tri}} and a continuous function $s:I\to(-1,1)$ be given. There is a unique bounded function $f:\Delta\to\R$ such that
\begin{equation}\label{eq:model}
 f(U_i(x,t))=\phi_i(x,t)+s(v_i(t))\,f(x,t)
\end{equation}
for every triangle $i$ of the subdivision and every $(x,t)\in\Delta$. The function $f$ is continuous, it vanishes on $\partial\Delta$, and its value at every vertex of the subdivision is the data value at this vertex.
\end{lemma}
\begin{proof}
Let $C_0(\Delta)$ be the space of continuous functions on $\Delta$ which vanish on $\partial\Delta$, with the supremum norm. For $g\in C_0(\Delta)$ define a function $\mathcal Sg$ on $\Delta$ by
\[
 (\mathcal Sg)(U_i(x,t))=\phi_i(x,t)+s(v_i(t))\,g(x,t)\qquad((x,t)\in\Delta)
\]
for every triangle $i$. We check that this definition is consistent on the edges of the subdivision. The image under $U_i$ of $\partial\Delta$ is the boundary of the triangle $i$, and $g$ vanishes on $\partial\Delta$. Hence the second term vanishes on all edges. The first term is the affine interpolant $\phi_i\circ U_i^{-1}$ of the data on the triangle $i$. On an edge shared by two triangles both interpolants are the affine interpolation between the data values at the two endpoints, so they agree. Thus $\mathcal Sg$ is well defined and continuous. On an edge contained in $\partial\Delta$ the data values at both endpoints are zero, so $\mathcal Sg$ vanishes on $\partial\Delta$ and $\mathcal Sg\in C_0(\Delta)$.

For $g,g'\in C_0(\Delta)$ we have $\|\mathcal Sg-\mathcal Sg'\|_\infty\le\smax\|g-g'\|_\infty$ with $\smax=\max_I|s|<1$. By the contraction principle $\mathcal S$ has a unique fixed point $f\in C_0(\Delta)$, and $f$ satisfies \eqref{eq:model}. If $\tilde f$ is another bounded solution of \eqref{eq:model}, then $g=f-\tilde f$ satisfies $g(U_i(x,t))=s(v_i(t))g(x,t)$ for all $i$. Since the triangles cover $\Delta$, this gives $\sup|g|\le\smax\sup|g|$ and $g=0$.

Finally, every vertex of the subdivision is the image under some $U_i$ of a vertex of $\Delta$. Since $f$ vanishes at the vertices of $\Delta$, equation \eqref{eq:model} and the definition of $\phi_i$ show that $f$ takes the prescribed value there.
\end{proof}

The growth of the sums of the absolute vertical contractions is again described by a transfer operator. Unlike on the square grid, the number of triangles with a given level map depends on the strip. In the strip $j$ there are $N-j$ triangles which point upward and $N-j-1$ triangles which point downward.

\begin{definition}[The Massopust FIS and its transfer operator]\label{def:tri-op}
Let a data set as in Definition~\textup{\ref{def:tri}} and a Lipschitz function $s:I\to\R$ with $0<|s(t)|<1$ throughout $I$ be given. The solution $f$ of \eqref{eq:model} is called the \emph{Massopust FIS} with these data and scaling function $s$. Put $G=\Gr f$. The \emph{system of level maps of the triangle} in Definition~\textup{\ref{def:levels}} has the $N^2$ triangles as cells, the maps $v_i$ as level maps and $r=|s|$ as its weight. The level maps in strip $j$ for upward and downward triangles are
\[
 v_{j,+}(t)=\frac{j+t}{N}\qquad\text{and}\qquad v_{j,-}(t)=\frac{j+1-t}{N},
\]
respectively, with the multiplicities $m_{j,+}=N-j$ and $m_{j,-}=N-j-1$. The transfer operator is therefore
\begin{equation}\label{transfer:tri}
 (\cT g)(t)=\sum_{j=0}^{N-1}\Bigl[(N-j)\,r\bigl(v_{j,+}(t)\bigr)g\bigl(v_{j,+}(t)\bigr)+(N-j-1)\,r\bigl(v_{j,-}(t)\bigr)g\bigl(v_{j,-}(t)\bigr)\Bigr],
\end{equation}
and $\Lambda$ denotes its growth rate \eqref{Lambda}. The terms \emph{supercritical}, \emph{critical} and \emph{subcritical} have the same meaning as in Definition~\textup{\ref{def:pressure}}.
\end{definition}
With $\smin=\min_I|s|$ and $\smax=\max_I|s|$, Lemma~\ref{weights}\,(iii) gives $N^2\smin\le\Lambda\le N^2\smax$. For a constant $s$ each triangle contributes $|s|$, so $\cT\one=N^2|s|\,\one$ and $\Lambda=N^2|s|$.

Adding an affine function $A$ to $f$ preserves both dimensions by a bi-Lipschitz shear. In~\eqref{eq:model} the new additive term at $p=(x,t)$ is
\[
  \phi_i(p)+A(U_ip)-s(v_i(t))A(p).
\]
For constant $s$ this term is affine. Subtracting a plane matching the boundary data therefore preserves the form of the equation for \emph{fixed} maps $U_i$. It can, however, reverse the ordering of the endpoint heights in Definition~\ref{def:tri}\,(b). Our dimension results use the orientations chosen from the zero-boundary table itself. For variable $s$ even the new additive term need not be affine. For $N=2$ every vertex of the subdivision lies on $\partial\Delta$, so that zero boundary values force $f=0$. The surface with four maps is treated in Section~\ref{gh:model} with different boundary data.

Existence in Lemma~\ref{tri:exist} allows zeros and changes of sign. For the dimension formula we require $s$ to be nowhere zero, hence of one sign on $I$.

To prove Theorem~\ref{thm:B}\,(b), assume some interior value is nonzero. For constant $s$, Theorem~\ref{thm:B}\,(b) gives the nondegenerate case of Theorem~\ref{thm:A}\,(b) since $\Lambda=N^2|s|$.

Zero data give $f=0$, and $s=0$ gives the piecewise affine interpolant. Both graphs have dimension two.

Here the data determine the orientation. Triangles in the same strip may induce different level maps, so a common interval need not determine the vertical factor.

\subsection{The equation for the sections and the upper bound}\label{tri:osc}
For a word $w=i_1\cdots i_n$ over the set $\cB$ of the triangles we write $U_w=U_{i_1}\circ\cdots\circ U_{i_n}$. Thus $U_w(x,t)=(l_w(x),v_w(t))$, and $l_w$ is an affine map with the constant derivative $l_w'=\pm N^{-n}$. As in Section~\ref{sec:prelim} we write $w_{\le m}=i_1\cdots i_m$ and $w_{>m}=i_{m+1}\cdots i_n$.

\begin{lemma}[Equation for the sections]\label{tri:iterated}
Put $A_\varnothing=b_\varnothing=0$ and $\widehat d_\varnothing=1$. For any word $w=i_1\cdots i_n$ over $\cB$ of length $n\ge1$ and all $(x,t)\in\Delta$ we have
\begin{equation}\label{tri:iter}
 f(U_w(x,t))=\sum_{m=0}^{n-1}\widehat d_{w_{\le m}}\bigl(v_{w_{>m}}t\bigr)\,\phi_{i_{m+1}}\bigl(U_{w_{>m+1}}(x,t)\bigr)+\widehat d_w(t)\,f(x,t).
\end{equation}
Consequently there are continuous functions $A_w$ and $b_w$ on $I$ such that
\begin{equation}\label{tri:sect}
 f(U_w(x,t))=A_w(t)+b_w(t)\,x+\widehat d_w(t)\,f(x,t)\qquad((x,t)\in\Delta),
\end{equation}
and the slope $b_w$ has the following two properties.
\begin{enumerate}
\item[\textup{(i)}] For a single triangle $i$ the function $b_i$ is the constant of Definition~\textup{\ref{def:tri}}.
\item[\textup{(ii)}] For two words $u$ and $u'$,
\begin{equation}\label{concat}
 b_{uu'}(t)=l_{u'}'\,b_u\bigl(v_{u'}t\bigr)+\widehat d_u\bigl(v_{u'}t\bigr)\,b_{u'}(t),\qquad \widehat d_{uu'}(t)=\widehat d_u\bigl(v_{u'}t\bigr)\,\widehat d_{u'}(t).
\end{equation}
\end{enumerate}
\end{lemma}
\begin{proof}
For $n=1$ formula \eqref{tri:iter} is \eqref{eq:model}. The induction step is the same as in the proof of Lemma~\ref{iterated}: apply \eqref{eq:model} with the triangle $i_1$ at the point $U_{w_{>1}}(x,t)$ and then the formula for the word $w_{>1}$. Each function $\phi_i$ is affine and each map $U_{w_{>m+1}}$ is affine and sends $(x,t)$ to a point whose first coordinate is an affine function of $x$ and whose second coordinate depends only on $t$. Hence every term of the sum in \eqref{tri:iter} is an affine function of $x$ whose coefficients are continuous in $t$, and \eqref{tri:sect} follows. Assertion (i) is the case $n=1$. For (ii) we apply \eqref{tri:sect} to $u$ at the point $U_{u'}(x,t)=(l_{u'}x,v_{u'}t)$ and then to $u'$ at the point $(x,t)$:
\[
 f(U_{uu'}(x,t))=A_u(v_{u'}t)+b_u(v_{u'}t)\,l_{u'}(x)+\widehat d_u(v_{u'}t)\bigl(A_{u'}(t)+b_{u'}(t)\,x+\widehat d_{u'}(t)\,f(x,t)\bigr).
\]
The second identity in \eqref{concat} follows directly from \eqref{dw}. Hence the terms which contain $f(x,t)$ in the last formula and in \eqref{tri:sect} for the word $uu'$ are equal, and the remaining affine functions of $x$ agree on the interval $\{x:(x,t)\in\Delta\}$. For $t<1$ this interval is not a single point, so the coefficients of $x$ agree. This is the first identity in \eqref{concat} for $t<1$, and it extends to $t=1$ by continuity.
\end{proof}

\begin{prop}[Upper bound]\label{tri:boxes}
For every data set as in Definition~\textup{\ref{def:tri}} there is a constant $C$ such that for all $n\ge1$
\begin{equation}\label{tri:boxbound}
 \cN_{N^{-n}}(G)\ \le\ C\,N^{2n}\sum_{m=0}^{n}\Bigl(\frac{\Lambda}{N}\Bigr)^{m}.
\end{equation}
\end{prop}
\begin{proof}
Apply the \hyperlink{increment}{increment estimate} after Lemma~\ref{cubes} to~\eqref{eq:model} in the maximum metric. The functions $\phi_i$ are affine, $s_i(x,t)=s(v_i(t))$ and $\delta_w=d_w^+$. The triangles $U_w(\Delta)$ of generation $n$ cover $\Delta$ and fit in squares of side $N^{-n}$. Lemma~\ref{weights}\,(ii) bounds the weight sum, so~\eqref{cubes:bound} yields~\eqref{tri:boxbound}.
\end{proof}

Projection onto $\Delta$ and Lemma~\ref{cubes} give
\begin{equation}\label{tri:sub}
 \HH G=\BB G=2\quad\text{if }\Lambda\le N,\qquad\upB G\le1+\log_N\Lambda\quad\text{if }\Lambda>N .
\end{equation}
Only the supercritical lower bound remains.

\subsection{Two words with the same level maps and different slopes}\label{tri:variable}
We say that two words $u=i_1\cdots i_n$ and $u'=i'_1\cdots i'_n$ of the same length have the \emph{same level history} if $v_{i_m}=v_{i'_m}$ for $1\le m\le n$. Then $v_u=v_{u'}$ and $\widehat d_u=\widehat d_{u'}$ by \eqref{dw}. Two triangles have the same level map if and only if they lie in the same strip and point in the same direction.

\begin{figure}[htbp]
\centering
\includegraphics[width=\linewidth]{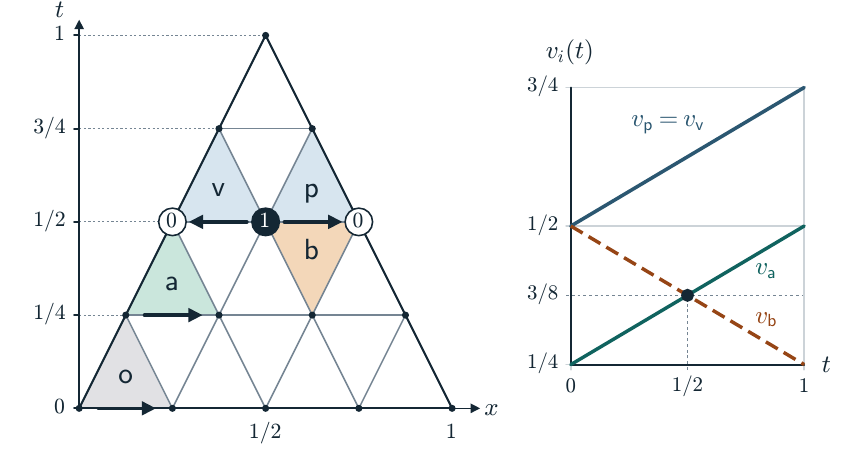}
\caption{The triangles used in Lemma~\ref{tri:meeting}, with $N=4$ and $j_0=2$. The lower-case labels $p,v,a,b,o$ correspond to $\mathrm{P},\mathrm{V},\mathrm{A},\mathrm{B},\mathrm{O}$ in the text.
The circled numbers are data values. All other nodes have value zero.
Arrows indicate the direction from $U_i(0,0)$ to $U_i(1,0)$. A right arrow means $\epsilon_i=1$ (also in a tie).
Triangles $\mathrm{P}$ and $\mathrm{B}$ share one arrow. The graphs on the right show
$v_{\mathrm{P}}=v_{\mathrm{V}}$ and $v_{\mathrm{A}}(1/2)=v_{\mathrm{B}}(1/2)=3/8$. The diagram was plotted in Python with coding assistance from OpenAI Codex.}
\label{fig:massopust}
\end{figure}

We use the five labels for triangles shown in Figure~\ref{fig:massopust}. Let $j_0\ge1$ be the smallest index such that some vertex at the level $j_0/N$ has a nonzero data value. The two endpoints of the row of vertices at this level lie on $\partial\Delta$ and carry the value zero. Going along this row from left to right, the data values therefore strictly decrease along some edge and strictly increase along some other edge. There are $N-j_0+1$ vertices in the row, including an interior one, so $1\le j_0\le N-2$.
\begin{itemize}
\item Choose upward-pointing triangles $\mathrm{P}$ and $\mathrm{V}$ in strip $j_0$ so that the data strictly decrease from left to right on the horizontal edge of $\mathrm{P}$ and strictly increase on that of $\mathrm{V}$. By Definition~\ref{def:tri} and \eqref{tri:slope},
\[
 l_{\mathrm{P}}'=\frac1N,\qquad l_{\mathrm{V}}'=-\frac1N,\qquad b_{\mathrm{P}}<0,\qquad b_{\mathrm{V}}<0,\qquad v_{\mathrm{P}}=v_{\mathrm{V}}.
\]
\item $\mathrm{A}$ denotes a triangle of the strip $j_0-1$ which points upward. Its horizontal edge lies at the level $(j_0-1)/N$, where all data values are zero. Hence $l_{\mathrm{A}}'=1/N$ and $b_{\mathrm{A}}=0$.
\item $\mathrm{B}$ denotes the triangle of the strip $j_0-1$ which points downward and whose horizontal edge is the horizontal edge of $\mathrm{P}$. Hence $l_{\mathrm{B}}'=1/N$ and $b_{\mathrm{B}}=b_{\mathrm{P}}<0$.
\item $\mathrm{O}$ denotes the triangle of the strip $0$ which contains the vertex $(0,0)$ of $\Delta$. Its horizontal edge lies on $\partial\Delta$, so that $l_{\mathrm{O}}(x)=x/N$, $v_{\mathrm{O}}(t)=t/N$ and $b_{\mathrm{O}}=0$.
\end{itemize}
The triangles $\mathrm{A}$ and $\mathrm{B}$ do not have the same level map, but their level maps agree at one point:
\begin{equation}\label{tri:half}
 v_{\mathrm{A}}\bigl(\tfrac12\bigr)=\frac{j_0-1+\frac12}{N}=\frac{j_0-\frac12}{N}=v_{\mathrm{B}}\bigl(\tfrac12\bigr).
\end{equation}

\begin{lemma}[Two words with the same level history]\label{tri:meeting}
Assume the data conditions of Theorem~\ref{thm:B}\,(b). For every continuous $s$ with $0<|s|<1$ on $I$, there are two words $\mathsf{W}_1,\mathsf{W}_2$ of the same length and a $\Gamma_0>0$ such that
\begin{enumerate}
\item[\textup{(a)}] $\mathsf{W}_1$ and $\mathsf{W}_2$ have the same level history, so that $v_{\mathsf{W}_1}=v_{\mathsf{W}_2}$ and $\widehat d_{\mathsf{W}_1}=\widehat d_{\mathsf{W}_2}$,
\item[\textup{(b)}] $l_{\mathsf{W}_1}'=l_{\mathsf{W}_2}'>0$,
\item[\textup{(c)}] $|b_{\mathsf{W}_1}(t)-b_{\mathsf{W}_2}(t)|\ge\Gamma_0$ for all $t\in I$,
\item[\textup{(d)}] the first letters of $\mathsf{W}_1$ and $\mathsf{W}_2$ are different.
\end{enumerate}

\end{lemma}
\begin{proof}
We argue by contradiction. If all the candidate slope differences vanish, the meeting of the two level maps at $1/2$ will force $b_{\mathrm{A}}=b_{\mathrm{B}}$. Use only middle words $w$ in which each letter has positive horizontal derivative. Include the empty word. Put
\[
 y_w=v_{w\mathrm{P}}(0)=v_{w\mathrm{V}}(0),\qquad
 R_w=\frac{b_{w\mathrm{P}}(0)-b_{w\mathrm{V}}(0)}
           {l'_{w\mathrm{P}}-l'_{w\mathrm{V}}} .
\]
The denominator is $2l'_w/N>0$. Prepending a letter $i$ with $l'_i>0$ and
using~\eqref{concat} gives
\[
        l'_iR_{iw}=b_i+s(v_i y_w)R_w .
\]
Indeed, the two suffixes have the same level at zero, and their
horizontal derivatives are opposite.

Suppose that $b_{\mathrm{P}w\mathrm{P}}(0)=b_{\mathrm{V}w\mathrm{V}}(0)$ for every such $w$.
Since $v_{\mathrm{P}}=v_{\mathrm{V}}$, another application of~\eqref{concat}
gives
\[
 R_w=\beta(y_w),\qquad
 \beta(y)=-\frac{b_{\mathrm{P}}+b_{\mathrm{V}}}{2s(v_{\mathrm{P}}y)} .
\]
Since $iw$ is still allowed when $l'_i>0$ and $y_{iw}=v_i y_w$, we obtain
\[
 b_i=l'_i\beta(v_i y_w)-s(v_i y_w)\beta(y_w).
\]
In each strip choose an upward triangle whose horizontal edge has left value at least its right value. Such an edge exists because both ends of the row have value zero. Even in a tie the horizontal derivative is positive. Thus we still have all level maps $t\mapsto(j+t)/N$, so for every $n$ we can choose an allowed word $w$ of length $n$ with $1/2\in v_w(I)$. Since $y_w\in v_w(I)$, this gives $|y_w-1/2|\le N^{-n}$. Apply the last identity to $i=\mathrm{A},\mathrm{B}$. Both letters have $l'_i=1/N$, and the right sides have the same limit by continuity of $\beta$ and~\eqref{tri:half}. This contradicts $b_{\mathrm{A}}=0>b_{\mathrm{B}}$.

Fix a witnessing $w$ and put $u_1=\mathrm{P}w\mathrm{P}$, $u_2=\mathrm{V}w\mathrm{V}$. These words have the same level history, distinct first letters and common derivative $l'_w/N^2>0$. By continuity, $|b_{u_1}-b_{u_2}|\ge\Gamma_1>0$ on $[0,N^{-p}]$ for some integer $p\ge0$. Put $\omega=\mathrm{O}^p$ and $\mathsf{W}_i=u_i\omega$. Since $v_\omega(I)=[0,N^{-p}]$ and $l'_\omega=N^{-p}$, \eqref{concat} gives
\[
 |b_{u_1\omega}(t)-b_{u_2\omega}(t)|=N^{-p}|b_{u_1}(v_\omega t)-b_{u_2}(v_\omega t)|
 \ge N^{-p}\Gamma_1=:\Gamma_0 .
\]
\end{proof}

\subsection{Blocks and proof of Theorem~\ref{thm:B}(b)}\label{tri:full}
We use the final level map to group words into rows. Only the two columns that witness the slope gap need the stronger agreement of their level histories.

In this subsection we assume that $\Lambda>N$. We fix the words $\mathsf{W}_1$, $\mathsf{W}_2$ and the number $\Gamma_0$ of Lemma~\ref{tri:meeting}, and a number $\rho$ with $1<\rho<\Lambda/N$. The rows and the columns are built from words of length $k$ over $\cB$, which are extended by a fixed number of letters in order to satisfy the hypotheses of Proposition~\ref{weighted}.

\paragraph{The retained words.}
For $k\ge1$ retain the words $w$ of length $k$ over $\cB$ with $d_w^->(\rho/N)^k$. Split these words according to the sign of $v_w'$. Let $\mathcal W_k$ be the class with the larger sum of $d_w^-$, choosing either class in a tie, and put
\[
 \Sigma_k=\sum_{w\in\mathcal W_k}d_w^- .
\]
For $w\in\mathcal W_k$ the interval $v_w(I)$ is one of the $N^k$ intervals $[cN^{-k},(c+1)N^{-k}]$. Since all level maps $v_w$ with $w\in\mathcal W_k$ have the same orientation, the interval determines the map $v_w$. We call each interval $\varrho=v_w(I)$ arising in this way a \emph{row}. Let $\cR_k$ be the set of these rows, and write $v_\varrho$ for the common level map of the words $w\in\mathcal W_k$ with $v_w(I)=\varrho$.

The rows are formed by the final level map and not by the level history. The words of a row may have different level histories, and their vertical contractions may then be different functions. For instance $v_{0,+}v_{1,+}$ and $v_{0,-}v_{N-2,-}$ both send $t$ to $y=(1+t)/N^2$, while the corresponding vertical contractions are $s(y)\,s((1+t)/N)$ and $s(y)\,s(1-(1+t)/N)$. Here a pair of columns with equal vertical contractions and separated slopes will suffice to verify \eqref{section:block-gap}.

\paragraph{The completed words.}
Let $J=[1/4,1/2]$. The rectangle $J\times[0,1/4]$ is contained in $\Delta$. Since the triangles $U_w(\Delta)$ with $|w|=n$ cover $\Delta$ and their diameters tend to zero, we can fix a word $\fw h$ over $\cB$ such that
\begin{equation}\label{tri:prefix}
 U_{\fw h}(\Delta)\subset\bigl(\tfrac14,\tfrac12\bigr)\times\bigl(0,\tfrac14\bigr).
\end{equation}
For $w\in\mathcal W_k$ let $\fw k_w$ be the letter $\mathrm{P}$ if $l_{\fw h}'\,l_w'>0$ and the letter $\mathrm{V}$ otherwise. The \emph{completed words} of $w$ are
\[
 \hat w_\iota=\fw h\,w\,\fw k_w\,\mathsf{W}_\iota,\qquad\iota=1,2 .
\]
They have the length $k+k_1$ with $k_1=|\fw h|+1+|\mathsf{W}_1|$, and we put $q=N^{k+k_1}$. The prefix $\fw h$ moves everything into the rectangle \eqref{tri:prefix}. The letter $\fw k_w$ makes the horizontal derivative positive. By Lemma~\ref{tri:meeting}\,(d) the two completions differ immediately after the common prefix $\fw h\,w\,\fw k_w$.
If $s<0$, restrict $k$ to the parity of $k_1$. Then every completed word has even length, and its signed product equals its weight. The estimates below hold along this subsequence.

\begin{lemma}[The blocks]\label{tri:blocks}\leavevmode
\begin{enumerate}
\item[\textup{(i)}] There is $c_0>0$ such that $c_0\Lambda^k\le\Sigma_k\le\Cd\Lambda^k$ for all sufficiently large $k$.
\item[\textup{(ii)}] For $w\in\mathcal W_k$ and $\iota=1,2$ we have $l_{\hat w_\iota}'=1/q$, and there is an integer $0\le \delta<q$, depending on $w$ and $\iota$, such that
\begin{equation}\label{tri:digit}
 4\,l_{\hat w_\iota}\Bigl(\frac{u+1}{4}\Bigr)-1=\frac{\delta+u}{q}\qquad(u\in I).
\end{equation}
Two different completed words with the same level map have different digits $\delta$.
\item[\textup{(iii)}] The level map of $\hat w_\iota$ is $\psi_\varrho=v_{\fw h}\circ v_\varrho\circ v_{\mathrm{P}}\circ v_{\mathsf{W}_1}$, where $\varrho$ is the row of $w$. With $Y=v_{\fw h}(I)\subset(0,1/4)$ we have $\psi_\varrho(Y)\subset Y$ for all $\varrho\in\cR_k$, and the sets $\psi_\varrho(Y)$, $\varrho\in\cR_k$, are pairwise disjoint.
\item[\textup{(iv)}] For $w\in\mathcal W_k$ we have $d_{\hat w_1}=d_{\hat w_2}$ and
\[
 \smin^{\,k_1}\,d_w^-\le d_{\hat w_\iota}(t)\le\smax^{\,k+k_1},\qquad
 |b_{\hat w_1}(t)-b_{\hat w_2}(t)|\ge\smin^{\,|\fw h|+1}\Bigl(\frac{\rho}{N}\Bigr)^{k}\Gamma_0\qquad(t\in I).
\]
\end{enumerate}
\end{lemma}
\begin{proof}
(i) By Lemma~\ref{weights}\,(ii) the total weight is comparable to $\Lambda^k$. Apply the \hyperlink{discard}{discarded weight estimate} of Section~\ref{sec:scheme} with $M=N^2$ and $R=\Lambda$. The chosen orientation of the level maps retains at least half of the remaining weight.

(ii) The derivative of $l_{\hat w_\iota}$ has absolute value $N^{-(k+k_1)}=1/q$. It is positive because $l_{\fw h}'\,l_w'\,l_{\fw k_w}'>0$ by the choice of $\fw k_w$ and $l_{\mathsf{W}_\iota}'>0$ by Lemma~\ref{tri:meeting}\,(b). The vertices of the subdivision of generation $n$ have the first coordinates $\gamma/(2N^n)$ with integers $\gamma$, because the vertices at the level $j/N^n$ are $((j/2+a)/N^n,j/N^n)$ for $a=0,\ldots,N^n-j$. With $n=k+k_1$ the map $l_{\hat w_\iota}$ is therefore $x\mapsto(x+\gamma/2)/q$ for an integer $\gamma$, and a direct computation gives \eqref{tri:digit} with $\delta=2\gamma+1-q$. By \eqref{tri:prefix} the map $l_{\hat w_\iota}$ sends $[0,1]$, and in particular $J$, into the interior of $J$. In the coordinate $u=4x-1$ this means that $(\delta+u)/q\in(0,1)$ for $u\in I$, hence $0\le \delta<q$. If two completed words have the same level map and the same digit, then they have the same maps $U_{\hat w_\iota}$. This is impossible for different words of the same length, because the triangles $U_w(\Delta)$ which belong to different words of the same length are different.

(iii) By Lemma~\ref{tri:meeting}\,(a) the two completed words of $w$ have the level map $v_{\fw h}\circ v_w\circ v_{\fw k_w}\circ v_{\mathsf{W}_1}$, and $v_{\fw k_w}=v_{\mathrm{P}}$, $v_w=v_\varrho$. We have $\psi_\varrho(Y)\subset v_{\fw h}(I)=Y$, and $Y\subset(0,1/4)$ by \eqref{tri:prefix}. Each level map sends $(0,1)$ into $(0,1)$. Hence $v_{\mathrm{P}}v_{\mathsf{W}_1}(Y)\subset(0,1)$, and $v_\varrho(v_{\mathrm{P}}v_{\mathsf{W}_1}(Y))$ is contained in the interior of the interval $\varrho$. Different rows are intervals with disjoint interiors, and $v_{\fw h}$ is injective. Therefore the sets $\psi_\varrho(Y)$ are pairwise disjoint.

(iv) Equal level histories give equal products. Factoring the weight of $\hat w_\iota$ into those of $\fw h$, $w$ and $\fw k_w\mathsf{W}_\iota$ gives the bounds for $d_{\hat w_\iota}$. Put $w'=\fw hw\fw k_w$. By~\eqref{concat} and Lemma~\ref{tri:meeting}\,(a),(b),
\[
 b_{\hat w_1}(t)-b_{\hat w_2}(t)=\widehat d_{w'}\bigl(v_{\mathsf{W}_1}t\bigr)\,\bigl(b_{\mathsf{W}_1}(t)-b_{\mathsf{W}_2}(t)\bigr),
\]
and $|\widehat d_{w'}|=d_{w'}\ge\smin^{\,|\fw h|+1}d_w^->\smin^{\,|\fw h|+1}(\rho/N)^k$. Lemma~\ref{tri:meeting}\,(c) gives the last estimate.
\end{proof}

\begin{proof}[Proof of Theorem~\ref{thm:B}\textup{(b)}]
By~\eqref{tri:sub}, it remains to show $\HH G\ge1+\log_N\Lambda$ for $\Lambda>N$. Take $k$ large with $k+k_1$ even if $s<0$, and apply Proposition~\ref{weighted}.

\emph{Step 1: the environment.} The set of rows is $\cR=\cR_k$, with the level maps $\psi_\varrho$ and the compact set $Y$ of Lemma~\ref{tri:blocks}\,(iii). The maps $\psi_\varrho$ are similarities of ratio $N^{-(k+k_1)}=1/q$. This gives the hypotheses (a) and (b) of Proposition~\ref{weighted}. For an environment $e$ we denote the coded level by $t(e)$. It belongs to $Y\subset(0,1/4)$ and satisfies $t(e)=\psi_{e_0}(t(\sigma e))$. The columns of the row $\varrho$ are the completed words $\hat w_\iota$ with $w\in\mathcal W_k$, $v_w(I)=\varrho$ and $\iota\in\{1,2\}$, with the digits of Lemma~\ref{tri:blocks}\,(ii). Each row has at least two columns, and the columns of a row have distinct digits.

\emph{Step 2: the sections.} For $u\in I$ put
\[
 F_e(u)=f\Bigl(\frac{u+1}{4},\,t(e)\Bigr).
\]
The point $((u+1)/4,t(e))$ lies in $J\times(0,1/4)\subset\Delta$, so $F_e$ is well defined, and $(e,u)\mapsto F_e(u)$ is continuous and bounded by $\|f\|_\infty$. Let $\hat w$ be a column of the row $e_0$ and let $\delta$ be its digit. Put $x=(u+1)/4$ and $t'=t(\sigma e)$. By \eqref{tri:digit} the first coordinate of $U_{\hat w}(x,t')$ is $((\delta+u)/q+1)/4$, and its second coordinate is $\psi_{e_0}(t')=t(e)$. Hence \eqref{tri:sect} gives
\[
 F_e\Bigl(\frac{\delta+u}{q}\Bigr)=f\bigl(U_{\hat w}(x,t')\bigr)=A_{\hat w}(t')+b_{\hat w}(t')\,\frac{u+1}{4}+d_{\hat w}(t')\,F_{\sigma e}(u).
\]
This is the recursion \eqref{randomrec} with the slope $B_{\hat w}(e)=b_{\hat w}(t(\sigma e))/4$ and the vertical contraction $d_{\hat w}(e)=d_{\hat w}(t(\sigma e))$. The coefficients depend continuously on $e$.

\emph{Step 3: domination and slope gap.} By Lemma~\ref{tri:blocks}\,(iv) and the definition of $\mathcal W_k$,
\[
 \smin^{\,k_1}\Bigl(\frac{\rho}{N}\Bigr)^{k}<d_{\hat w}(e)\le\smax^{\,k+k_1}<1 .
\]
The left side exceeds $1/q=N^{-k-k_1}$ as soon as $(N\smin)^{k_1}\rho^k>1$, which holds for large $k$ because $\rho>1$. This is condition (ii) of Section~\ref{sec:setting}. For $w\in\mathcal W_k$ with $v_w(I)=e_0$ the two columns $\hat w_1$ and $\hat w_2$ have the same vertical contraction, and their slopes differ by at least
\[
 \Gamma=\tfrac14\,\smin^{\,|\fw h|+1}\Bigl(\frac{\rho}{N}\Bigr)^{k}\Gamma_0>0 .
\]
This is the slope gap (iii) of Section~\ref{sec:setting}.

\emph{Step 4: the sections lie on the surface.} Let $G'$ be the image of $G\cap(J\times I\times\R)$ under the map $(x,t,z)\mapsto(4x-1,t,z)$. This map is Lipschitz together with its inverse, so $\HH G\ge\HH G'$. The set $G'$ is contained in $I^2\times\R$ and contains the sets $\{(u,t(e),F_e(u)):u\in K_e\}$. This is hypothesis (c) of Proposition~\ref{weighted} for $G'$.

\emph{Step 5: the rate.} By Lemma~\ref{tri:blocks}\,(i), (iv), the weights $a_{\varrho\hat w_\iota}=\smin^{k_1}d_w^-$ satisfy \eqref{weighted:lower} and $S=2\smin^{k_1}\Sigma_k\ge 2\smin^{k_1}c_0\Lambda^k$. Since $|\cR|\le N^k$, $q=N^{k+k_1}$ and $\HH G'\le\HH G$, the \hyperlink{block-est}{block bound} of Section~\ref{sec:scheme} gives $\HH G\ge1+\log_N\Lambda$.
\end{proof}

\subsection{Examples}\label{tri:examples} In both examples replacing $s$ by $-s$ leaves the operator and the two dimensions unchanged by Theorem~\ref{thm:B}\,(b).
\begin{example}[A vertical scaling function with critical endpoint values]\label{tri:ex1}
Let $N=3$ and $s(t)=(1+\min\{t,1-t\})/3$. Then $s(0)=s(1)=1/3$, which is the positive critical value of a constant factor. The strip $1$ contains three triangles, and on the levels of this strip $s\ge4/9$. On the other six triangles $s\ge1/3$. Hence $\cT\one\ge(6\cdot\tfrac13+3\cdot\tfrac49)\,\one=\tfrac{10}{3}\,\one$, and $\Lambda\ge10/3>3$ by Lemma~\ref{weights}\,(iii). For every nonzero value at the interior vertex, Theorem~\ref{thm:B}\,(b) gives $\HH G=\BB G=1+\log_3\Lambda>2$.
\end{example}

\begin{example}[Two numerical values]\label{tri:certificate}
Let $N=3$ and assume in both cases that the value at the interior vertex is nonzero. For $s(t)=(40+t)/100$ the principle of Example~\ref{ex:odd}, applied to $p=\cT^{14}\one$ in the Bernstein basis of degree $15$, gives
\begin{gather*}
 3.63001550223489<\Lambda<3.63001550223491,\\
 \HH G=\BB G=1+\log_3\Lambda\approx2.17351401596 .
\end{gather*}
For $s(t)=(3+t)/5$ the same principle with $p=\cT^{12}\one$ and degree $13$ gives $6.00376744192<\Lambda<6.00376744193$ and $\HH G=\BB G\approx2.63150111978$. The comparisons are carried out in rational arithmetic.
\end{example}

\section{The Geronimo--Hardin FIS}\label{gh:model}
We use the four maps of Geronimo and Hardin~\cite{gh} with a constant factor $|s|<1$.

\subsection{Definition and statement}\label{sec:gh-def}
All six nodes of this subdivision lie on the boundary of the triangle. The boundary values can therefore not be assumed to be zero, as in Section~\ref{tri:model}. Instead we subtract the affine function which takes the prescribed values at the three vertices. Three numbers remain. They measure how far the values at the midpoints are from the plane through the three vertex points, and they are the only part of the data which enters the result.

We use affine coordinates $(x,t)$ with barycentric coordinates $(1-x-t,x,t)$. Thus
\[
 \Delta=\{(x,t):x\ge0,\ t\ge0,\ x+t\le1\},
\]
with the vertices $V_1=(0,0)$, $V_2=(1,0)$ and $V_3=(0,1)$. If $(x_{\mathrm E},y_{\mathrm E})$ are Euclidean coordinates in which the triangle is equilateral with the vertices $(0,0)$, $(1,0)$ and $(1/2,\sqrt3/2)$, then $x=x_{\mathrm E}-y_{\mathrm E}/\sqrt3$ and $t=2y_{\mathrm E}/\sqrt3$. This change of coordinates is linear and does not change the dimensions of graphs. As before we call $t$ the level. In this section the symbol $\Delta$ always denotes the triangle above.

\begin{definition}[Data set, normalized data and maps]\label{def:gh}
A \emph{data set} consists of six real values, one at each vertex of $\Delta$ and one at the midpoint of each side. Let $A$ be the affine function on $\Delta$ which takes the data values at the three vertices. The \emph{normalized data} are the differences between the data values and the values of $A$ at the six nodes. They vanish at the vertices, and we denote the normalized values at the midpoints $(1/2,0)$, $(0,1/2)$ and $(1/2,1/2)$ by $a$, $b$ and $c$, respectively. The maps $U_i:\Delta\to\Delta$ and the affine functions $\phi_i$ on $\Delta$, $1\le i\le4$, are given by the table
\[
\begin{array}{c|c|l}
i&2U_i(x,t)&\phi_i(x,t)\\ \hline
1&(t,x)&bx+at\\
2&(1+x,\,1-x-t)&c(1-x-t)+at\\
3&(1-x-t,\,1+t)&c(1-x-t)+bx\\
4&(1-x,\,1-t)&c(1-x-t)+bx+at .
\end{array}
\]
\end{definition}
This is the construction of~\cite[Theorem~2.2]{gh} for the subdivision of $\Delta$ into four triangles, with the maps in the ordering of~\cite[\S1.3]{bv}. The maps $U_1$, $U_2$ and $U_3$ send $\Delta$ onto the triangles of the subdivision which contain $V_1$, $V_2$ and $V_3$, and $U_4$ sends $\Delta$ onto the middle triangle. A direct check at the vertices shows that $\phi_i$ is the affine function whose value at each vertex of $\Delta$ is the normalized value at the image of this vertex under $U_i$. The six interpolation points are coplanar if and only if $a=b=c=0$.

\begin{figure}[htbp]
\centering
\includegraphics[width=\linewidth]{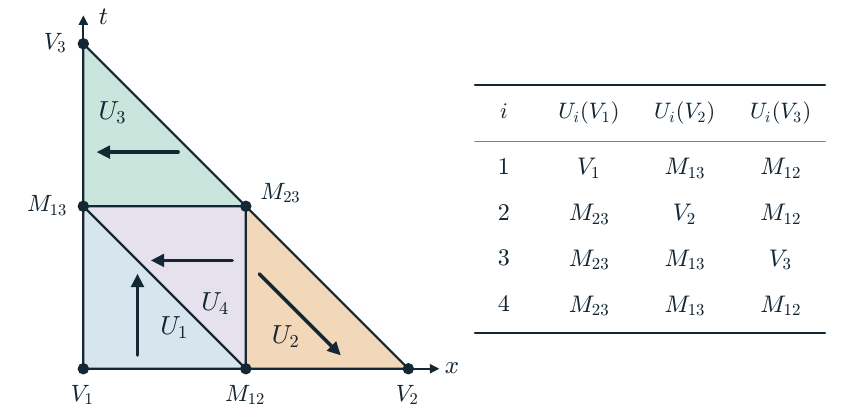}
\caption{The Geronimo--Hardin maps in the coordinates of Definition~\ref{def:gh}.
The midpoints $M_{12},M_{13},M_{23}$ have normalized values $a,b,c$, respectively.
Each arrow is the image under $U_i$ of the directed horizontal segment $(x,1/3)$, with $x$ increasing from $1/12$ to $7/12$. The table lists the images of the vertices. The diagram was plotted in Python with coding assistance from OpenAI Codex.}
\label{fig:gh-maps}
\end{figure}

Unlike the maps of Section~\ref{tri:model}, the maps $U_i$ do not all send horizontal lines to horizontal lines. Figure~\ref{fig:gh-maps} shows how $U_1$ turns a horizontal segment vertical and $U_2$ makes it oblique. Sections will be taken only for compositions of these maps whose linear part is a multiple of the identity (Section~\ref{sec:gh-words}).

The existence and the continuity of the surface are contained in~\cite[Theorem~2.2]{gh}. The following lemma gives in addition the folding map of the triangle and the series \eqref{gh:series}, which are used below.

\begin{lemma}[Existence]\label{gh:exist}
Let $|s|<1$ and let $a,b,c$ be real numbers.
\begin{enumerate}
\item[\textup{(i)}] There are a continuous map $\TD:\Delta\to\Delta$ and a continuous function $\Phi:\Delta\to\R$ such that
\[
 \TD(U_ip)=p\qquad\text{and}\qquad\Phi(U_ip)=\phi_i(p)\qquad(p\in\Delta,\ 1\le i\le4).
\]
\item[\textup{(ii)}] The function
\begin{equation}\label{gh:series}
 f=\sum_{j=0}^{\infty}s^j\,\Phi\circ\TD^{\,j}
\end{equation}
is continuous on $\Delta$. It is the unique bounded function on $\Delta$ which satisfies
\begin{equation}\label{gh:eq}
 f(U_ip)=\phi_i(p)+s\,f(p)\qquad(p\in\Delta,\ 1\le i\le4).
\end{equation}
\item[\textup{(iii)}] The function $f$ vanishes at the three vertices of $\Delta$ and takes the values $a$, $b$, $c$ at the midpoints $(1/2,0)$, $(0,1/2)$, $(1/2,1/2)$.
\end{enumerate}
\end{lemma}
We call $\TD$ the \emph{folding map of the triangle}.
\begin{proof}
(i) The four triangles $U_i(\Delta)$ cover $\Delta$. The middle triangle $U_4(\Delta)$ shares an edge with each of the other three, and two of the triangles $U_1(\Delta)$, $U_2(\Delta)$, $U_3(\Delta)$ meet in a single midpoint, which also belongs to $U_4(\Delta)$. It therefore suffices to compare $U_i^{-1}$ with $U_4^{-1}$ on the common edge for $i=1,2,3$. On such an edge the two inverse maps agree at the two endpoints. For instance the common edge of the triangles $1$ and $4$ has the endpoints $(1/2,0)$ and $(0,1/2)$, and both $U_1^{-1}$ and $U_4^{-1}$ send them to $V_3$ and $V_2$, respectively. Since the inverse maps are affine, they agree on the whole edge. Hence $\TD$ is well defined and continuous. The functions $\phi_i\circ U_i^{-1}$ are the affine interpolants of the normalized data on the four triangles. On a common edge two of them interpolate the same two values, so they agree, and $\Phi$ is well defined and continuous.

(ii) The series converges uniformly because $\Phi$ is bounded and $|s|<1$, so $f$ is continuous. For $p\in\Delta$ we have $\TD^{\,j}(U_ip)=\TD^{\,j-1}(p)$ for $j\ge1$, and therefore
\[
 f(U_ip)=\Phi(U_ip)+\sum_{j\ge1}s^j\,\Phi\bigl(\TD^{\,j-1}p\bigr)=\phi_i(p)+s\,f(p).
\]
If $\tilde f$ is another bounded solution of \eqref{gh:eq}, then $g=f-\tilde f$ satisfies $g(U_ip)=s\,g(p)$. Since the four triangles cover $\Delta$, this gives $\sup|g|\le |s|\sup|g|$ and $g=0$.

(iii) By the table, $\TD$ fixes the three vertices and sends each midpoint to a vertex. The function $\Phi$ vanishes at the vertices and takes the values $a,b,c$ at the midpoints. Hence all terms of \eqref{gh:series} with $j\ge1$ vanish at the six nodes, and $f=\Phi$ there.
\end{proof}

\begin{definition}[The Geronimo--Hardin FIS]\label{def:gh-fis}
Let a data set and $|s|<1$ be given, and let $A$, $a$, $b$, $c$ be as in Definition~\textup{\ref{def:gh}}. The function $f+A$, where $f$ is the function of Lemma~\textup{\ref{gh:exist}}, is called the \emph{Geronimo--Hardin FIS} with these data and the vertical scaling factor $s$.
\end{definition}
The function $f+A$ takes the six prescribed values. It satisfies an equation of the form \eqref{gh:eq} with the same factor $s$ and with $\phi_i$ replaced by the affine function $\phi_i+A\circ U_i-sA$. Its graph is therefore the union of its images under the four maps $(p,z)\mapsto(U_ip,\ \phi_i(p)+A(U_ip)-sA(p)+sz)$. To see that the graph is the attractor, let $L$ bound the Lipschitz constants of the four additive terms in the equilateral metric $d$. In the metric $\max\{d(p,p'),\varepsilon|z-z'|\}$ the maps have Lipschitz constants at most $\max\{1/2,|s|+\varepsilon L\}<1$ for sufficiently small $\varepsilon>0$. These maps send the interpolation points at the vertices of $\Delta$ to the interpolation points at the vertices of the triangle $U_i(\Delta)$. The graph of $f+A$ is the image of the graph of $f$ under a shear which is Lipschitz together with its inverse. We therefore write $G=\Gr f$ and compute the dimensions of $G$.

There are four cells, each with vertical contraction ratio $|s|$. Thus $\Lambda=4|s|$ and, for $s\ne0$, $1+\log_2\Lambda=3+\log_2|s|$.

For $s=0$ the piecewise affine interpolant $\Phi$ in Lemma~\ref{gh:exist} has graph dimension two.

For coplanar data $a=b=c=0$, so all $\phi_i$ vanish, $f=0$ and the original graph is planar. For noncoplanar data we prove Theorem~\ref{thm:A}\,(c) using compositions whose linear part is a multiple of the identity.

\subsection{The upper bound}\label{sec:gh-upper}
For a word $w=i_1\cdots i_n$ over $\{1,2,3,4\}$ we write $U_w=U_{i_1}\circ\cdots\circ U_{i_n}$, and $w_{>m}=i_{m+1}\cdots i_n$ as before.

\newpage
\begin{lemma}[Equation for the compositions]\label{gh:iterated}
For every word $w=i_1\cdots i_n$ and every $p\in\Delta$,
\begin{equation}\label{gh:iter}
 f(U_wp)=\alpha_w(p)+s^n\,f(p),\qquad\text{where}\qquad\alpha_w=\sum_{m=0}^{n-1}s^m\,\phi_{i_{m+1}}\circ U_{w_{>m+1}}
\end{equation}
is an affine function on $\Delta$. For two words $u$ and $u'$,
\begin{equation}\label{gh:concat}
 \alpha_{uu'}=\alpha_u\circ U_{u'}+s^{|u|}\,\alpha_{u'} .
\end{equation}
\end{lemma}
\begin{proof}
Iterate~\eqref{gh:eq}. Each summand is affine. Applying~\eqref{gh:iter} first to $u$ at $U_{u'}p$ and then to $u'$ at $p$ gives~\eqref{gh:concat}.
\end{proof}

\begin{prop}[Upper bound]\label{gh:boxes}
For $0<|s|<1$ there is a constant $C$ such that for all $n\ge1$
\begin{equation}\label{gh:boxbound}
 \cN_{2^{-n}}(G)\ \le\ C\,4^{n}\sum_{m=0}^{n}(2|s|)^{m}.
\end{equation}
Consequently $\HH G=\BB G=2$ if $|s|\le1/2$, and $\upB G\le3+\log_2|s|$ if $|s|>1/2$.
\end{prop}
\begin{proof}
For the \hyperlink{increment}{increment estimate} after Lemma~\ref{cubes} use the Euclidean metric of the equilateral triangle, pulled back to $\Delta$ by the coordinate change in Section~\ref{sec:gh-def}. Each $U_i$ then contracts by $1/2$ and $\phi_i$ is Lipschitz. In~\eqref{gh:eq} the multiplier is $s$, so $\delta_w=|s|^{|w|}$. For the grid count in Lemma~\ref{cubes} use the original $(x,t)$ coordinates. The triangles $D_w=U_w(\Delta)$ of generation $n$ cover $\Delta$ and lie in squares of side $2^{-n}$ by the dyadic subdivision. The weight sum at length $m$ is $(4|s|)^m$, so take $N=2$ and $\Lambda=4|s|$. Projection onto $\Delta$ gives the lower bound two.
\end{proof}
In the rest of this section we assume that $|s|>1/2$ and $(a,b,c)\ne(0,0,0)$, and we prove that $\HH G\ge3+\log_2|s|$.

\subsection{Three slope gaps}\label{sec:gh-gaps}
The maps $U_1$, $U_2$ and $U_3$ exchange or mix the two coordinates, but their squares do not. By the table of Definition~\ref{def:gh},
\begin{equation}\label{gh:squares}
 U_{11}(x,t)=\Bigl(\frac x4,\frac t4\Bigr),\qquad U_{22}(x,t)=\Bigl(\frac{x+3}4,\frac t4\Bigr),\qquad U_{33}(x,t)=\Bigl(\frac x4,\frac{t+3}4\Bigr).
\end{equation}
Thus $U_{ii}$ is the homothety of ratio $1/4$ with the centre $V_i$, for $i=1,2,3$. By \eqref{gh:iter} we have $f(U_{ii}p)=H_i(p)+s^2f(p)$ with the affine function
\[
 H_i=\alpha_{ii}=\phi_i\circ U_i+s\,\phi_i .
\]
All three planar maps $U_{ii}$ have linear part $\tfrac14\operatorname{Id}$, and the vertical factor is $s^2$ in each recursion. To use two of them as columns we first relabel the vertices so that the side joining their centres is horizontal. The required gap is then a difference of derivatives along this side.

\begin{lemma}[Three slope gaps]\label{gh:gaps}
Write $\partial_v H=DH\,v$, with no normalization of $v$. The derivatives along the three sides satisfy
\begin{align*}
 \partial_{V_2-V_1}(H_1-H_2)&=a+s(b+c),\\
 \partial_{V_3-V_1}(H_1-H_3)&=b+s(a+c),\\
 \partial_{V_3-V_2}(H_2-H_3)&=c+s(a+b).
\end{align*}
If $|s|<1$, $s\ne-1/2$ and $(a,b,c)\ne(0,0,0)$, at least one of these three numbers is not zero.
\end{lemma}
\begin{proof}
By the table of Definition~\ref{def:gh},
\begin{align*}
 H_1(x,t)&=\bigl(\tfrac a2+sb\bigr)x+\bigl(\tfrac b2+sa\bigr)t,\\
 H_2(x,t)&=\tfrac c2\,t+\bigl(\tfrac a2+sc\bigr)(1-x-t)+sa\,t,\\
 H_3(x,t)&=\tfrac c2\,x+\bigl(\tfrac b2+sc\bigr)(1-x-t)+sb\,x .
\end{align*}
The directions $V_2-V_1$, $V_3-V_1$ and $V_3-V_2$ are $(1,0)$, $(0,1)$ and $(-1,1)$, and the three formulas follow by differentiation. If all three differences vanished, subtraction would give $(1-s)(a-b)=(1-s)(a-c)=0$. Thus $a=b=c$ since $|s|<1$, and the first equation gives $(1+2s)a=0$, impossible for $s\ne-1/2$ and nonzero data.
\end{proof}

\noindent At $s=-1/2$ both dimensions are two by Proposition~\ref{gh:boxes}.

\paragraph{A reduction by symmetry.}
The construction is symmetric with respect to the permutations of the vertices of $\Delta$. Indeed, by the table, for $i\le3$ the map $U_i$ fixes $V_i$ and sends the other two vertices $V_j$ and $V_k$ to the midpoints of the sides $V_iV_k$ and $V_iV_j$, respectively, and $U_4$ sends every vertex to the midpoint of the opposite side. An affine map is determined by the images of the three vertices, and this description does not depend on the numbering of the vertices. Hence, if $\varrho$ is a permutation of $\{1,2,3\}$ and $A_\varrho$ is the affine map of $\Delta$ with $A_\varrho(V_i)=V_{\varrho(i)}$, then $A_\varrho U_iA_\varrho^{-1}=U_{\varrho(i)}$ for $i\le3$ and $A_\varrho U_4A_\varrho^{-1}=U_4$. The function $f\circ A_\varrho^{-1}$ is therefore the function of Lemma~\ref{gh:exist} for the data transported by $A_\varrho$, and its graph is the image of $G$ under the invertible affine map $(p,z)\mapsto(A_\varrho p,z)$. Renumbering the vertices we may and do assume that the first of the three numbers of Lemma~\ref{gh:gaps} is not zero:
\begin{equation}\label{gh:gap0}
 \Gamma_0:=|\partial_x(H_1-H_2)|=|a+s(b+c)|>0 .
\end{equation}

\subsection{Words with trivial orientation}\label{sec:gh-words}
Proposition~\ref{weighted} requires horizontal maps of the form $x\mapsto(c+x)/q$, and the sections must be mapped to sections. We therefore use only the words $w$ for which $U_w$ is the composition of a homothety with positive ratio and of a translation. The next lemma shows that there are enough of them.

\begin{lemma}[Words with trivial orientation]\label{gh:words}
For each even $n\ge2$ there is a family $\mathcal W_n$ of exactly
$4^{n-2}$ words of length $n$ such that
\[
 U_w(x,t)=\bigl((x+i_w)/2^n,(t+j_w)/2^n\bigr)
\]
with distinct pairs of nonnegative integers $(i_w,j_w)$ satisfying
$i_w+j_w\le 2^n-1$.
\end{lemma}
\begin{proof}
\emph{Linear parts.} Identify $(x,t)$ with $(x,t,-x-t)$. By Definition~\ref{def:gh}, twice the linear parts of $U_1,U_2,U_3$ interchange coordinates $1,2$, then $2,3$, then $1,3$, respectively. Twice the linear part of $U_4$ is minus the identity and commutes with the three transpositions.

\emph{Completing a prefix.} For each of the $4^{n-2}$ prefixes of length $n-2$, invert the permutation contributed by letters other than $4$. Write the inverse as a product of at most two transpositions. Append the corresponding letters and fill the remaining places with $4$. The resulting permutation is the identity, so the total number of transpositions is even. Since $n$ is even, the number of letters $4$ is also even. The linear part is therefore $2^{-n}$ times the identity. Fix one completion per prefix to obtain exactly $4^{n-2}$ distinct words.

\emph{Translations.} Each $2U_i$ has integer coefficients, so $2^nU_w(0,0)=(i_w,j_w)$ is integral. Applying $U_w(\Delta)\subset\Delta$ to $(0,0)$ and $(1,0)$ gives $i_w,j_w\ge0$ and $i_w+j_w+1\le2^n$. Equal pairs would yield identical triangles, whereas distinct words of length $n$ have triangles with disjoint interiors.
\end{proof}

\subsection{Proof of Theorem~\ref{thm:A}(c)}\label{sec:gh-proof}
\begin{proof}[Proof of Theorem~\ref{thm:A}\,(c)]
By Proposition~\ref{gh:boxes} it remains to prove that $\HH G\ge3+\log_2|s|$ when $|s|>1/2$ and $(a,b,c)\ne(0,0,0)$. By the reduction of Section~\ref{sec:gh-gaps} we may assume \eqref{gh:gap0}. Fix a large even $n$, take $\mathcal W_n$ from Lemma~\ref{gh:words} and put $\cR_n=\{j_w:w\in\mathcal W_n\}$.

We complete each word twice. The crucial point for the final estimate is that the number of added letters is independent of $n$.

\emph{Step 1: the completed words.} For $w\in\mathcal W_n$ and $\iota\in\{0,1\}$ let
\[
 \hat w_0=11\,w\,11,\qquad\hat w_1=11\,w\,22 .
\]
By \eqref{gh:squares} and Lemma~\ref{gh:words}, with $q=2^{n+4}$,
\begin{equation}\label{gh:completed}
 U_{\hat w_\iota}(x,t)=\Bigl(\frac{2x+8i_w+6\iota}{2q},\ \frac{2t+8j_w}{2q}\Bigr).
\end{equation}
The square $[0,1/2]^2$ is contained in $\Delta$, and $U_{\hat w_\iota}$ maps it into itself. In the coordinates $x'=2x$ and $t'=2t$ on this square the map $U_{\hat w_\iota}$ becomes
\[
 (x',t')\longmapsto\Bigl(\frac{x'+8i_w+6\iota}{q},\ \frac{t'+8j_w}{q}\Bigr).
\]
The prefix $11$ moves everything into the square. The suffixes $11$ and $22$ are the pair of columns.

\emph{Step 2. The environment.}
For $j\in\cR_n$ let $k_j=\#\{w\in\mathcal W_n:j_w=j\}$. The maps $\psi_j(t')=(t'+8j)/q$ send $I$
to pairwise disjoint subintervals of $I$, giving (a) and (b)
of Proposition~\ref{weighted}. Write $t'(e)$ for the coded level,
so $t'(e)=\psi_{e_0}(t'(\sigma e))$. Each word in row $j$ gives
two columns with digits $8i_w$ and $8i_w+6$. These digits are
distinct in the row and lie in $\{0,\ldots,q-1\}$. Thus there
are $2k_j\ge2$ columns.

\emph{Step 3: the sections.} For $x'\in I$ put $F_e(x')=f(x'/2,\,t'(e)/2)$. This function is continuous in $(e,x')$ and bounded by $\|f\|_\infty$. Let $\hat w$ be a column of the row $e_0$, let $\delta_{\hat w}$ be its digit, and let $p=(x'/2,t'(\sigma e)/2)\in[0,1/2]^2$. By \eqref{gh:completed} and \eqref{gh:iter},
\[
 F_e\Bigl(\frac{x'+\delta_{\hat w}}{q}\Bigr)=f\bigl(U_{\hat w}p\bigr)=\alpha_{\hat w}(p)+s^{n+4}\,F_{\sigma e}(x').
\]
The function $\alpha_{\hat w}$ is affine, so this is the recursion \eqref{randomrec} with the vertical contraction $d=s^{n+4}=|s|^{n+4}$ for all columns and with the slope $B_{\hat w}(e)=\frac12\,\partial_x\alpha_{\hat w}$. The completed words have even length $n+4$, so $d$ is positive for either sign of $s$. Since $|s|>1/2$, we have $1/q=2^{-(n+4)}<d<1$, which is condition (ii) of Section~\ref{sec:setting}.

\emph{Step 4: the slope gap.} Let $w\in\mathcal W_n$ and $u=11\,w$. By \eqref{gh:concat},
\[
 \alpha_{\hat w_0}=\alpha_u\circ U_{11}+s^{n+2}H_1,\qquad\alpha_{\hat w_1}=\alpha_u\circ U_{22}+s^{n+2}H_2 .
\]
By \eqref{gh:squares} the maps $U_{11}$ and $U_{22}$ differ by a translation, so the affine functions $\alpha_u\circ U_{11}$ and $\alpha_u\circ U_{22}$ differ by a constant. Hence $\partial_x(\alpha_{\hat w_0}-\alpha_{\hat w_1})=s^{n+2}\,\partial_x(H_1-H_2)$, and by \eqref{gh:gap0}
\[
 |B_{\hat w_0}(e)-B_{\hat w_1}(e)|=\tfrac12\,|s|^{n+2}\,\Gamma_0>0 .
\]
This is the slope gap (iii) of Section~\ref{sec:setting} with $\Gamma=|s|^{n+2}\Gamma_0/2$.

\emph{Step 5: the rate.} Let $G'$ be the image of $G\cap([0,1/2]^2\times\R)$ under the map $(x,t,z)\mapsto(2x,2t,z)$. Then $\HH G\ge\HH G'$, and $G'$ contains the sets $\{(x',t'(e),F_e(x')):x'\in K_e\}$, which is (c) of Proposition~\ref{weighted}. Each column has weight $|s|^{n+4}$, so
\[
 S=2|\mathcal W_n|\,|s|^{n+4}
   = \frac{|s|^4}{8}(4|s|)^n .
\]
Since $|\cR_n|\le 2^n$, $q=2^{n+4}$ and $4|s|>2$, the \hyperlink{block-est}{block bound}
of Section~\ref{sec:scheme} gives $\HH G\ge3+\log_2|s|$.
\end{proof}

\section{Surfaces of Weierstrass type}\label{sec:weierstrass}
The product of two tents reduces to the square interpolation theorem. For the cosine product we use a linear change of coordinates and a one-dimensional graph theorem. Both cases have the same upper bound.

\begin{definition}[Surface of Weierstrass type]\label{def:weier}
Let $b\ge2$ be an integer, let $0<|s|<1$, and let $\phi:\R^2\to\R$ be a Lipschitz function which is $\Z^2$-periodic. Put
\begin{equation}\label{weier}
 W_{\phi,b,s}(x,y)=\sum_{j=0}^{\infty}s^j\,\phi(b^jx,b^jy)\qquad((x,y)\in I^2).
\end{equation}
The graph of $W_{\phi,b,s}$ is called a \emph{surface of Weierstrass type}.
\end{definition}
The series converges uniformly, so $W=W_{\phi,b,s}$ is continuous. For integers $0\le i,j<b$ and $(x,y)\in I^2$ the periodicity of $\phi$ gives
\begin{equation}\label{weier:eq}
 W\Bigl(\frac{i+x}{b},\frac{j+y}{b}\Bigr)=\phi\Bigl(\frac{i+x}{b},\frac{j+y}{b}\Bigr)+s\,W(x,y),
\end{equation}
since for every $m\ge1$ the vector $b^{m-1}(i,j)$ has integer coordinates and hence
\[
 \phi\bigl(b^{m-1}(i+x),b^{m-1}(j+y)\bigr)=\phi(b^{m-1}x,b^{m-1}y).
\]

\subsection{The upper bound}\label{sec:w-upper}
The same series extends $W$ to a continuous $\Z^2$-periodic function on $\R^2$. Throughout this section $\Gr W$ denotes only the graph over $I^2$.

\begin{lemma}[Upper bound]\label{w:boxes}
Let $W=W_{\phi,b,s}$ be as in Definition~\textup{\ref{def:weier}}. There is a constant $C$ such that for all $n\ge1$
\begin{equation}\label{w:boxbound}
 \cN_{b^{-n}}(\Gr W)\ \le\ C\,b^{2n}\sum_{m=0}^{n}(b|s|)^{m}.
\end{equation}
Consequently $\HH\Gr W=\BB\Gr W=2$ if $b|s|\le1$, and $\upB\Gr W\le3+\log_b|s|$ if $b|s|>1$.
\end{lemma}
\begin{proof}
Apply the \hyperlink{increment}{increment estimate} after Lemma~\ref{cubes} to~\eqref{weier:eq} with $U_{ij}(x,y)=((i+x)/b,(j+y)/b)$, $\phi_{ij}=\phi\circ U_{ij}$ and $s_{ij}=s$. The images of the square form the $b$-adic grid. With $N=b$ and $\delta_w=|s|^{|w|}$ the weight sum at depth $m$ is $(b^2|s|)^m$. Apply~\eqref{cubes:bound} with $\Lambda=b^2|s|$ and project onto the square for the lower bound of two.
\end{proof}

\subsection{Product of tent functions}\label{sec:w-tent}
The function in Section~\ref{sec:model} is four times the series below for $b=2$.

\begin{corollary}[Product of tent functions]\label{cor:tent-surface}
Let $b\ge2$ be an integer, $0<|s|<1$, $\tau(r)=\operatorname{dist}(r,\Z)$ and
\[
 W(x,y)=\sum_{j=0}^\infty s^j\tau(b^jx)\tau(b^jy),\qquad (x,y)\in I^2.
\]
Then $\HH\Gr W=\BB\Gr W=\max\{2,\,3+\log_b|s|\}$.
\end{corollary}
\begin{proof}
The series converges uniformly by comparison with $\sum_j |s|^j/4$.
By evenness and periodicity of $\tau$, the graph consists of four isometric
copies of its restriction to $[0,1/2]^2$. This restricted graph is
bi-Lipschitz equivalent to the graph of $F(u,v)=4W(u/2,v/2)$ on $I^2$.

Let $T$ be the folding map of order $b$. Then $T(u)=2\tau(bu/2)$,
so $bu/2\equiv\pm T(u)/2$ modulo $1$. Multiplication by any integer
power $b^j$, $j\ge0$, preserves this congruence. Separating the first
term of the series gives
\[
 F(u,v)=uv+sF(Tu,Tv).
\]
Take $Z_{ij}=F(i/b,j/b)$ and put $e=T(1)\in\{0,1\}$.
Since $F$ vanishes on both coordinate axes, the equation at $(1,1)$
gives $F(1,1)=c=(1-se)^{-1}$ and $P_Z(u,v)=cuv$.
At every grid node $(u,v)$ the point $(Tu,Tv)$ is a corner.
Thus $uv+scT(u)T(v)$ agrees with $F$ at every node. It is bilinear on
each cell, so it equals $\Phi_Z$. Hence $F$ satisfies \eqref{raw}.
Since $T(1/b)=1$, the normalized datum at $(1/b,1/b)$ is
\[
 Z_{11}-P_Z(1/b,1/b)=sc(1-e/b^2)\ne0.
\]
Theorem~\ref{main}\,(iii) gives both dimensions of $\Gr F$.
The restricted graph thus gives the claimed Hausdorff lower bound for $\Gr W$.
Lemma~\ref{w:boxes} gives the matching upper box bound, since the product
of the two bounded Lipschitz tents is Lipschitz and $\Z^2$-periodic.
\end{proof}

\subsection{Product of cosines}\label{sec:w-cos}
For the product of cosines, a linear change of coordinates reduces the lower bound to the Hausdorff dimension of a one-variable graph. We compute this dimension for both signs of $s$ and apply Lemma~\ref{slicing}.

\begin{prop}[Product of cosines]\label{ex:cosine-surface}
Let $b\ge2$ be an integer, $0<|s|<1$ and $\phi(x,y)=\cos(2\pi x)\cos(2\pi y)$. Then
\[
 \HH\Gr W_{\phi,b,s}=\BB\Gr W_{\phi,b,s}=\max\{2,\,3+\log_b|s|\}.
\]
\end{prop}
\begin{proof}
By Lemma~\ref{w:boxes} it suffices to prove that $\HH\Gr W\ge3+\log_b|s|$ when $b|s|>1$, where $W=W_{\phi,b,s}$.

\emph{Step 1: separation of the variables.} Let $W_1(r)=\sum_{j\ge0}s^j\cos(2\pi b^jr)$ be the Weierstrass function. Since $\cos(2\pi x)\cos(2\pi y)=\frac12\cos(2\pi(x+y))+\frac12\cos(2\pi(x-y))$,
\[
 W(x,y)=\tfrac12\,W_1(x+y)+\tfrac12\,W_1(x-y).
\]
Pairing consecutive terms gives $W_1(r)=\sum_{j\ge0}(s^2)^j\psi(b^{2j}r)$ with the real analytic, $1$-periodic function $\psi(r)=\cos(2\pi r)+s\cos(2\pi br)$. Since $b^{-2}<s^2<1$, the dichotomy of Ren and Shen~\cite{renshen} applies. Uniform convergence and orthogonality give $\widehat W_1(b^j)=s^j/2$. If $W_1$ were analytic, integration by parts would give $\pi(b|s|)^j=|\widehat{W_1^{\prime}}(b^j)|\le\|W_1^{\prime}\|_\infty$, contradicting $b|s|>1$. Thus the graph has Hausdorff dimension $2+\log_{b^2}s^2=2+\log_b|s|$ for either sign of $s$. For $s>0$ this also follows from Shen~\cite{shen}.

For a second proof, set $\theta_j=1/2$ if $s^j<0$ and $\theta_j=0$ otherwise. Then
\[
 W_1(r)=\sum_{j\ge0}|s|^j\cos\bigl(2\pi(b^jr+\theta_j)\bigr).
\]
Iuzhakov~\cite[Theorem~1.1]{iuzhakov} gives the same dimension over $I$ since $b^{-1}<|s|<1$. By periodicity the graph over $\R$ is a countable union of translates of the graph over any closed unit interval. Hence
\[ \HH\Gr(W_1|_{[r_0,r_0+1]})=2+\log_b|s| \qquad(r_0\in\R). \]

\emph{Step 2: new coordinates.} The linear map $(x,y)\mapsto(x_+,x_-)=(x+y,x-y)$ is invertible. Let $\tilde W(x_+,x_-)=\frac12W_1(x_+)+\frac12W_1(x_-)$. The image of $I^2$ contains the square $R=[1/2,3/2]\times[-1/2,1/2]$, because a point of $R$ has $x=(x_++x_-)/2\in I$ and $y=(x_+-x_-)/2\in I$. Hence $\Gr W$ contains the image of the graph $\tilde G$ of $\tilde W$ over $R$ under an invertible linear map, and $\HH\Gr W\ge\HH\tilde G$.

\emph{Step 3: slicing.} For a fixed $x_-\in[-1/2,1/2]$ the section $\{(x_+,x_-,\tilde W(x_+,x_-)):x_+\in[1/2,3/2]\}$ of $\tilde G$ is the image of the graph of $W_1$ over a period under the map $(r,z)\mapsto(r,x_-,\frac12z+\frac12W_1(x_-))$, which is Lipschitz together with its inverse. Its Hausdorff dimension is therefore $2+\log_b|s|$. We apply Lemma~\ref{slicing} to the projection $\prj(x_+,x_-,z)=x_-$ and to the Lebesgue measure $\mu$ on $[-1/2,1/2]$, with $\asec=2+\log_b|s|$ and $\alev=1$, since $\mu(B(x_-,r))\le2r$. It gives $\HH\tilde G\ge3+\log_b|s|$.
\end{proof}

\section*{Further questions}
For the Massopust triangle, which conditions on separate cell factors $s_i$ would allow the argument of Section~\ref{tri:full} to work for every parameter vector in a prescribed range? Two words with the same level history may then have different vertical factors. More generally, for which affine systems with a common invariant line can one find enough blocks that preserve a family of sections and give the slope gap in~\eqref{section:block-gap}?

On the square, when all normalized rows are constant, the question after Example~\ref{sq:counterexample} reduces to the dimension of a one-variable graph. For $\Lambda>N$ and a non-Lipschitz profile, which level-dependent factors give equality of the Hausdorff and box dimensions?

\section*{Acknowledgements}
\noindent\textit{Use of AI.}
In November and December 2026, the author used ChatGPT (Astra) and Codex from \href{https://openai.com/}{OpenAI}, together with Claude Fable~5.2 from \href{https://www.anthropic.com/}{Anthropic}, to explore proof strategies, check estimates, prepare formal proofs, and draft, revise, and typeset the manuscript. The final revision used Codex for Windows (version 26.1218.6710.0).

Under the author's direction, Codex assisted in developing and refining the arguments for negative scaling on the square and for Theorems~\ref{thm:C} and~\ref{thm:D}, extending Corollary~\ref{cor:tent-surface} to all integer bases $b\ge 2$, constructing the example of Lipschitz sections in Section~\ref{sec:typical} together with its proof, deriving Corollary~\ref{cor:exceptional-levels} and the bounded variation criterion after Proposition~\ref{sq:box-dichotomy}, and writing the Python code for Figures~\ref{fig:massopust} and~\ref{fig:gh-maps}. Codex also helped simplify the increment, branch sum, slope, and section estimates.

The materials shared with these tools included the author's own manuscripts and proof files, as well as mathematical sources that the author had permission to share.

The author directed the research, exercised independent mathematical judgement throughout, personally verified all mathematical arguments and figures, checked every reference against the original sources, and assumes full responsibility for the results and their presentation.

\medskip\noindent\textit{Funding.} This research received no specific grant from any funding agency in the public, commercial or not-for-profit sectors.

\medskip\noindent\textit{Competing interests.} The author declares no competing interests.

\medskip\begin{samepage}\noindent\textit{Data and code availability.} The results are theoretical and involve no empirical data. The supplement contains Lean~4.35.0 proofs of Theorem~\ref{rg} and Theorems~A--D, formal checks of auxiliary results and examples, an index of the corresponding declarations and verification instructions. The proof guide explains how the declarations combine. In Proposition~\ref{ex:cosine-surface} the supplement checks both deductions. It proves the required instance of the dichotomy for the paired series using Iuzhakov's arbitrary-phase theorem~\cite{iuzhakov}.\par\end{samepage}

\end{document}